\documentclass[12pt]{article}
\usepackage[margin=0.8in]{geometry}
\usepackage{algcompatible}
\usepackage{caption}
\providecommand{\keywords}[1]{\small \quad \quad \textbf{Keywords:} #1}
\usepackage{titlesec}
\usepackage[hidelinks]{hyperref}
\hypersetup{colorlinks=true, linkcolor=blue, filecolor=magenta, urlcolor=cyan, citecolor=blue}
\usepackage[affil-it]{authblk}
\usepackage{graphicx}
\usepackage{multirow}
\usepackage{amsmath,amssymb,amsfonts}
\usepackage{amsthm}
\usepackage{mathrsfs}
\usepackage[title]{appendix}
\usepackage{xcolor}
\usepackage{textcomp}
\usepackage{manyfoot}
\usepackage{booktabs}
\usepackage{longtable}
\usepackage{nicematrix}
\usepackage{natbib}
\usepackage[linesnumbered,ruled,vlined]{algorithm2e}

\SetCommentSty{AlgoCommentStyle}
\usepackage{algorithmicx}
\usepackage{algpseudocode}
\usepackage{listings}
\usepackage{xspace}
\usepackage{dsfont}
\usepackage{cleveref}
\usepackage{amsmath}
\usepackage[font=small, labelfont=bf, margin=1cm]{caption}
\usepackage{subcaption}
\usepackage{tabularx}
\usepackage{url}
\usepackage{makecell}
\usepackage{orcidlink}
\usepackage{threeparttable}

\usepackage{tikz}
\usepackage{tikz-3dplot}
\usepackage{tikzscale}
\usepackage{pgfplots}
\usetikzlibrary{arrows}
\usetikzlibrary{shapes}
\usetikzlibrary{snakes}
\usetikzlibrary{patterns}
\usetikzlibrary{backgrounds,topaths}

\newcommand{\ROMAN}[1]{\uppercase\expandafter{\romannumeral#1}}

\newcommand{\roundone}[1]{{\color{roundonecolor}#1}}
\colorlet{roundonecolor}{black}
\newcommand{\roundtwo}[1]{{\color{roundtwocolor}#1}}
\colorlet{roundtwocolor}{black}

\newcommand{\MILP}{{MILP}\xspace}
\newcommand{\MINLP}{{MINLP}\xspace}
\newcommand{\LP}{{\rm LP}\xspace}
\newcommand{\LPG}{\texttt{LPG\,\%}\xspace}

\newcommand{\solver}[1]{\textsc{#1}\xspace}

\newcommand{\MIP}{{MIP}\xspace}

\newcommand{\CS}{\mathcal{S}}

\newcommand{\C}{\mathcal{C}}

\newcommand{\X}{\mathcal{X}}

\newcommand{\Y}{\mathcal{Y}}
\newcommand{\I}{{\mathcal{I}}}

\newcommand{\J}{{\mathcal{J}}}
\newcommand{\K}{{\mathcal{K}}}

\newcommand{\BIN}{\{0,1\}}
\newcommand{\sto}{{\rm ~s.t.}}

\newcommand{\tbS}{\texttt{S}\xspace}
\newcommand{\tbT}{\texttt{T}\xspace}
\newcommand{\tbMT}{\texttt{MT}\xspace}
\newcommand{\tbG}{\texttt{G\,\%}\xspace}

\newcommand{\tbST}{\texttt{ST}\xspace}
\newcommand{\tbSR}{\texttt{SR}\xspace}

\newcommand{\UB}{z_{\rm UB}\xspace}
\newcommand{\LB}{z_{\rm LB}\xspace}
\newcommand{\tbUB}{\texttt{UB}\xspace}
\newcommand{\tbLB}{\texttt{LB}\xspace}

\newcommand{\tbZLP}{{z}_{\rm LP}\xspace}
\newcommand{\tbZ}{{z}\xspace}

\newcommand{\tbIT}{\texttt{It}\xspace}

\newcommand{\better}{\texttt{b}}
\newcommand{\STAR}{\texttt{*}}

\newcommand{\cplex}{\solver{CPLEX}}
\newcommand{\gurobi}{\solver{Gurobi}}
\newcommand{\xpress}{\solver{Xpress}}

\newcommand{\SCFLP}{{\rm SCFLP}\xspace}
\newcommand{\CFLP}{{\rm CFLP}\xspace}
\newcommand{\BnC}{branch-and-cut\xspace}

\newcommand{\MP}{{\rm MP}\xspace}

\newcommand{\OA}{{\rm OA}\xspace}
\newcommand{\VCG}{{\rm DV\&CG}\xspace}
\newcommand{\DCG}{{\rm DCG}\xspace}
\newcommand{\tbVCG}{\texttt{DV\&CG}\xspace}

\newcommand{\tbDCGBC}{\texttt{DCG-B\&C}\xspace}
\newcommand{\tbDCGCP}{\texttt{DCG-CP}\xspace}
\newcommand{\tbEA}{\texttt{EA}\xspace}

\newcommand{\tbGreedy}{\texttt{DV\&CG-I}\xspace}
\newcommand{\tbVCGA}{{\texttt{DV\&CG-5}}\xspace}
\newcommand{\tbVCGB}{{\texttt{DV\&CG-2}}\xspace}
\newcommand{\tbVCGC}{{\texttt{DV\&CG-1}}\xspace}

\theoremstyle{plain}
\newtheorem{Theorem}{Theorem}[section]
\newtheorem{corollary}[Theorem]{Corollary}
\newtheorem{lemma}[Theorem]{Lemma}
\newtheorem{remark}[Theorem]{Remark}
\newtheorem{example}[Theorem]{Example}

\newtheorem{proposition}[Theorem]{Proposition}

\crefname{Theorem}{Theorem}{Theorems}
\crefname{example}{Example}{Examples}
\crefname{observation}{Observation}{Observations}
\crefname{remark}{Remark}{Remarks}
\crefname{proposition}{Proposition}{Propositions}
\crefname{property}{Property}{Propertys}
\crefname{lemma}{Lemma}{Lemmas}
\crefname{corollary}{Corollary}{Corollaries}
\crefname{algocf}{Algorithm}{Algorithms}	
\crefname{table}{Table}{Tables}	
\crefname{figure}{Figure}{Figures}
\crefname{algorithm}{Algorithm}{Algorithms}
\crefname{section}{Section}{Sections}

\title{An efficient delayed variable-and-constraint generation framework for the sequential competitive facility location problem}

\author[a]{Zhou Xiao}
\author[b]{Wei Lv}
\author[a]{Wei-Kun Chen}
\author[c]{Yu-Hong Dai}

\affil[a]{\small School of Mathematics and Statistics/Beijing Key Laboratory on MCAACI, Beijing Institute of Technology, Beijing 100081, China\\\textit{\{xiaozhou,chenweikun\}@bit.edu.cn}}
\affil[b]{\small School of Mathematics and Computational Science, Xiangtan University, Xiangtan 411105, China\\\textit{lvwei@xtu.edu.cn}}
\affil[c]{\small Academy of Mathematics and Systems Science, Chinese Academy of Sciences, Beijing 100190, China\\\textit{dyh@lsec.cc.ac.cn}}
\date{\small \today}

\begin{document}
	
\maketitle

\begin{abstract}
    We investigate the sequential competitive facility location problem (\SCFLP) where two companies, called the leader and the follower, attempt to maximize their market share in a competitive market by sequentially opening a limited number of new facilities, assuming customers patronize all open facilities in proportion to their attractiveness.
    The \SCFLP is a bilevel mixed integer nonlinear programming (\MINLP) problem and can be reformulated as a max-min problem. 
    We propose an efficient delayed variable-and-constraint generation (\VCG) algorithm to solve the problem where exponential numbers of variables and constraints are dynamically added.
    The proposed \VCG algorithm iteratively solves the master and separation problems, 
    and refines the master problem by adding new variables and constraints (corresponding to the solution of the separation problem),
    until an optimal solution of the \SCFLP is found.
    Both the master and separation problems are \MINLP problems but can be solved by linear programming-based branch-and-cut algorithms, where outer approximation cuts are used to approximate the nonlinear constraints and are separated on the fly.
    One key advantage of the proposed \VCG algorithm is that the nonlinear constraints in the underlying formulation are much simpler than those in the underlying formulation of a state-of-the-art branch-and-cut algorithm,
    which makes the overall procedure able to converge much more quickly.
    By extensive computational experiments, we show that the \VCG algorithm significantly outperforms two state-of-the-art algorithms in the literature.
    In particular, using the proposed \VCG algorithm, we are able to prove optimality for many instances and find better feasible solutions than those in the literature.
	\vspace{8pt} \\
\end{abstract}

\section{Introduction}
In the competitive facility location problem (\CFLP), companies make strategic decisions on the facility locations to provide services to attract customers in a shared market.
Each customer patronizes the open facilities according to some \emph{customer choice behavior}, which is determined by practical factors such as distance, price, transportation cost, and facility capacity.
Each company competes with competitors in order to maximize his/her own market share or revenue.
\CFLP arises in a wide variety of applications such as 
locating retail facilities \citep{Aboolian2007,Mendez2023b}, 
opening new shopping malls \citep{Fernandez2017,Drezner2018},
building park-and-ride facilities \citep{Aros-vera2013,Freire2016},
and designing preventive healthcare networks \citep{Zhang2012,Krohn2021}.
For more details and applications of \CFLP{s}, we refer to the surveys \citet{Eiselt1997,Plastria2001,Kress2012,Hajipour2023,Drezner2024}.

One fundamental category of \CFLP{s} is related to competition type.
In the static \CFLP, a company plans to open new facilities to attract customers in a shared market with the assumption
that competitors' facility locations are known in advance, and they do not react to the entrant of the company \citep{Benati2002,Haase2014,Ljubic2018,Mai2020,Mendez2025}.
The static \CFLP corresponds to a short-term view, where the characteristics of the competition are fixed and the time required for competitors to react is sufficiently long (because of the high cost of strategic changes \citep{Latifi2022}).
In contrast, in the sequential \CFLP, it is assumed that competitors will respond to the entrant by changing their facility locations, and 
the entrant takes competitor reactions into consideration and makes long-term location decisions.
It can be regarded as a leader-follower Stackelberg game \citep{Stackelberg1934}, where a precedence in decision-making is presented.
Specifically, the leader opens facilities to maximize his/her market share while foreseeing that the follower selects an optimal strategy to open facilities.
The sequential \CFLP has been investigated in various contexts; see \citet{Drezner1998,Kucukaydin2012,Roboredo2013,Alekseeva2015,Drezner2015,Gentile2018,Biesinger2016,Qi2024}.
In addition to the static and sequential \CFLP{s}, the simultaneous \CFLP was also investigated in the literature \citep{Godinho2010,Konak2022}, where companies make decisions simultaneously and repeatedly to find a (possible) \emph{Nash equilibrium} solution.

Another critical aspect of \CFLP{s} is the \emph{customer choice/patronizing behavior}.
The patronizing behavior of customers is typically unknown and affected by the attractiveness of open facilities, and thus different choice rules are proposed to reflect the customer behavior in different contexts.
In particular, the binary choice rule assumes a customer patronizes the facility that has the highest attractiveness to him/her \citep{Roboredo2013,Alekseeva2015}.
This rule implies that all the demand of a customer is assigned to a single facility.
Different from that in the binary choice rule, in the proportional choice rule, 
customers will distribute demand across \emph{all available facilities} in proportion to their attractiveness.
The proportional choice rule includes the multinomial logit (MNL) choice model \citep{McFadden1974} and the gravity choice model \citep{Huff1964} as special cases, and has been widely used in the literature \citep{Drezner1998,Saiz2009,Kucukaydin2011,Kucukaydin2012,Biesinger2016,Lin2022,Qi2017,Qi2024}.
For other choice rules, we refer to \citet{Biesinger2016,Mendez2023b,Lin2024,Chen2026} and the references therein.

In this paper, we study the sequential \CFLP (\SCFLP) 
under the proportional choice rule, in which the leader first opens $p~(p \geq 1)$ facilities to maximize his/her market share foreseeing that the follower in turn chooses $q~(q \geq 1)$ facilities to maximize his/her market share \citep{Biesinger2016,Qi2024}.
Our motivation is to develop an exact algorithm for solving this bilevel mixed integer nonlinear programming (\MINLP) problem with high computational performance.

\subsection{Existing solution approaches}
In this subsection, we will review the heuristic and exact solution approaches of solving the \SCFLP under the proportional choice rule.
For solution approaches of \CFLP{s} with other competition types or under other customer choice rules, we refer to the surveys \citet{Plastria2001,Kress2012,Gentile2018,Drezner2024,Mendez2025} and the references therein.

The \SCFLP is NP-hard, as it includes the NP-hard static \CFLP as a special case \citep{Benati2000}.
This intrinsic difficulty has motivated the development of heuristic approaches to obtain feasible solutions.
\citet{Drezner1998} considered a special case of the \SCFLP, where the leader and the follower each locate only a single facility (i.e., $p=q=1$), and proposed three heuristic algorithms to find a feasible solution, namely, brute force enumeration, pseudo mathematical programming, and gradient based search.
\citet{Biesinger2016} investigated the general case with arbitrary positive integers $p$ and $q$ and developed an evolutionary algorithm to search for a feasible solution.
In each iteration, the algorithm tried to improve the current solution for the leader, where for a fixed leader's solution, the follower's problem was converted to a mixed integer linear programming (\MILP) problem and was solved by off-the-shelf \MILP solvers.
\citet{Kucukaydin2012} developed tabu search algorithms to find feasible solutions for the leader. 
The follower's problem (for a fixed leader's solution) in \citet{Kucukaydin2012} is an \MINLP problem that was solved to optimality using a customized branch-and-bound algorithm.
A similar tabu search algorithm was developed by \citet{Qi2017},
where, in each iteration, the algorithm explored an improved solution for the leader, and the corresponding follower's problem was solved by implicitly enumerating all feasible follower's solutions.

Exact approaches have also been developed to find global optimal solutions for the \SCFLP.
\citet{Saiz2009} investigated the special case $p=q=1$ and developed a branch-and-bound algorithm that provides an $\epsilon$-optimal solution.
\citet{Kucukaydin2011} considered a similar \SCFLP to that of \citet{Kucukaydin2012} but limited the follower to reacting to the leader by adjusting the attractiveness levels of its existing open facilities, 
rendering the follower's problem a convex nonlinear programming problem. 
This allows for applying the Karush-Kuhn-Tucker (KKT) conditions to convert the \SCFLP into a single-level problem.
Computational results on instances with up to only $30$ customers and $5$ potential facility locations for the leader were reported by \citet{Kucukaydin2011}.
The KKT conditions are no longer applicable if the follower's problem contains discrete variables.
\citet{Lin2022} addressed this issue by applying the value-function-based approach to reformulate the \SCFLP into a single-level problem with an exponential number of constraints.
To tackle this, they proposed an exact iterative algorithm that gradually adds the constraints and bounds the optimal value by solving a series of upper bounding problems and lower bounding problems.
\citet{Qi2024} derived an equivalent single-level \MINLP formulation, where each nonlinear constraint is a hypograph form of the leader's objective function for a fixed follower's location decision.
{\citet{Qi2024} designed an exact delayed constraint generation (\DCG) algorithm and implemented it in a \BnC framework, where two classes of linear valid inequalities (i.e., submodular and bulge inequalities) are used to approximate the nonlinear constraints and are separated at the nodes of the search tree.}
To the best of our knowledge, the \DCG algorithm of \citet{Qi2024} is the state-of-the-art exact approach for solving the \SCFLP.

{Note that the constraints in the underlying formulation of the \DCG algorithm of \citet{Qi2024} are highly nonlinear; every constraint contains many ratio functions, each of which corresponds to the leader's captured demand from a customer (for a fixed follower's solution). 
Due to this, a huge number of submodular and bulge inequalities is usually required to approximate the nonlinear constraints, making the \DCG algorithm converge very slowly. 
In this paper, we attempt to bypass this difficulty by developing a new efficient approach that does not need to approximate such highly nonlinear constraints.}

\subsection{Contributions and outlines}\label{contribution}

The main contribution of this paper is the proposed delayed variable-and-constraint generation (\VCG) algorithm that is able to find a global solution for the \SCFLP but does not require directly handling the highly nonlinear constraints. In particular,
\begin{itemize}
    \itemsep=5pt
    \item[$\bullet$] 
    We decompose the highly nonlinear constraints of \citet{Qi2024} into multiple ``simple'' ones, each of which contains only a small number of ratio functions, and develop an equivalent \roundtwo{\MINLP formulation} for the \SCFLP with exponential numbers of variables and constraints.
    To solve the formulation, we develop a \VCG algorithm that iteratively solves a master problem and a separation problem until an optimal solution is obtained.
    The master problem considers a subset of the follower's solutions, and solving it provides a valid upper bound for the \SCFLP.
    Given a solution of the master problem, the separation problem provides a valid lower bound for the \SCFLP and finds a new follower's solution, which enables to add a new set of variables and constraints to the master problem (as to cut off the current infeasible solution).
    The two problems are \MINLP problems but can be solved by linear programming (\LP)-based \BnC algorithms in which outer approximation (\OA) cuts are used to approximate the nonlinear constraints and are separated on the fly.
    \roundtwo{We also provide a theoretical analysis of the proposed \VCG algorithm, establishing its finite convergence and characterizing its worst-case iteration complexity.}

    \item[$\bullet$] 
    \roundtwo{
    We further investigate from a theoretical perspective how different decompositions of the nonlinear constraints affect the efficiency of the proposed \VCG algorithm.
    The result shows that compared with that with a coarser decomposition, the \VCG algorithm with a finer decomposition of the nonlinear constraints (where each constraint contains a smaller number of ratio functions) enjoys two key advantages, 
    which render the proposed \VCG algorithm able to achieve a better overall performance.
    First, the \LP relaxation of the underlying formulation is much stronger;
    second, the nonlinear constraints can be approximated by \OA cuts more quickly.
    These two features also illustrate the computational advantage of the proposed \VCG algorithm with a relatively fine decomposition (e.g., each constraint typically involves a single ratio function)
    over the state-of-the-art \DCG algorithm of \citet{Qi2024}---a special case of the \VCG algorithm in which the highly nonlinear constraints are not decomposed.
    }
\end{itemize}
\noindent Extensive computational results on a testbed of benchmark instances demonstrate that the proposed \VCG algorithm outperforms the state-of-the-art \DCG algorithm of \citet{Qi2024} by two orders of magnitude in terms of CPU time and the state-of-the-art evolutionary algorithm of \citet{Biesinger2016} in terms of solution quality.
In particular, using the proposed \VCG algorithm, we are able to prove optimality for many instances and find better feasible solutions than those in \citet{Biesinger2016}.
We also conduct a sensitivity analysis to evaluate the computational efficiency of the proposed \VCG algorithm under various parameter settings.

The remainder of the paper is organized as follows. 
\cref{sect:formulation} reviews the bilevel formulation of the \SCFLP and discusses the difficulty of solving it. 
\roundone{\cref{sect:DVCG} develops the \VCG algorithm, analyzes the	 theoretical properties, and highlights its advantages over the state-of-the-art \DCG algorithm of \citet{Qi2024}.}
\cref{sect:computationalresults} reports the computational results. 
\cref{sect:conclusion} draws the conclusions.
\section{Problem formulation}\label{sect:formulation}
Let $\I$ be the set of customers, and $\J$ and $\K$ be 
the sets of potential facility locations considered by the leader and the follower, respectively.
Each customer $i \in \I$ has a demand $d_i$.
The attractiveness of facility $j \in \J$ and facility $k \in \K$ to customer $i \in \I$ are denoted by $w_{ij}$ and $v_{ik}$, \roundone{respectively,} which are determined by practical factors such as distance, price, transportation cost, and facility capacity.
We introduce the binary variable $x_j$ to denote whether the leader opens facility $j \in \J$, and similarly, 
the binary variable $y_k$ to denote whether the follower opens facility $k \in \K$.
Then, under the proportional choice rule where customers distribute their demand over all open facilities in proportion to their attractiveness, 
the probability of a customer $i \in \I$ patronizing the leader's facilities is given by
\begin{equation}\label{Ldef}
    L_i(x,y) = \frac{\sum_{j \in \J} w_{ij} x_j}{\sum_{j \in \J} w_{ij} x_j+\sum_{k \in \K} v_{ik} y_k}.
\end{equation}
Analogously, the probability of a customer $i \in \I$ patronizing the follower's facilities is given by 
\begin{equation}\label{Fdef}
    F_i(x,y) = \frac{\sum_{k \in \K} v_{ik} y_k}{\sum_{j \in \J} w_{ij} x_j+\sum_{k \in \K} v_{ik} y_k}.
\end{equation}

In the \SCFLP, the leader attempts to open $p~(p \geq 1)$ facilities from the candidate set $\J$ to maximize his/her market share under the constraint that the follower in turn chooses $q~(q \geq 1)$ facilities from the candidate set $\K$ to maximize his/her market share.
Mathematically, this problem can be formulated as the following bilevel \roundone{\MINLP  problem}:
\begin{subequations}\label{model:leader}
    \begin{align}
        (\text{Leader}) \qquad
        \roundtwo{\max}~ & \roundtwo{L(x,\hat{y}) = \sum\limits_{i\in \I} d_i L_i(x,\hat{y})} \label{obj:leader} \\
        \sto~~ & \sum_{j \in \J} x_j = p, \label{leader_facility} \\
        & x \in \BIN^{|\J|}, \label{leader_integer}
    \end{align}
\end{subequations}
where $\hat{y}$ is an optimal solution of the follower's problem:
\begin{subequations} \label{model:follower}
    \begin{align}
        (\text{Follower}) \qquad
        \roundtwo{\max}~ & \roundtwo{F(x,y) = \sum\limits_{i\in \mathcal{I}} d_i F_i(x,y)} \label{obj:follower} \\
        \sto~~ & \sum_{k \in \K} y_k = q, \label{follower_facility} \\
        & y \in \BIN^{|\K|}. \label{follower_integer}
    \end{align}
\end{subequations}
The objective functions \eqref{obj:leader} and \eqref{obj:follower} maximize the market share of the leader and the follower, respectively.
Constraints \eqref{leader_facility} and \eqref{follower_facility} restrict the number of open facilities for the leader and follower to be $p$ and $q$, respectively.
Finally, constraints \eqref{leader_integer} and \eqref{follower_integer} are the integrality constraints of the decision variables.
Throughout, a point $(\hat{x},\hat{y})$ is a \emph{bilevel feasible solution} of \eqref{model:leader}--\eqref{model:follower} if $\hat{x}$ is feasible for problem \eqref{model:leader} and $\hat{y}$ is optimal for problem \eqref{model:follower} with $x = \hat{x}$;
it is called \emph{bilevel optimal} if $L(\hat{x},\hat{y}) \geq L(x,y)$ for any bilevel feasible solution $(x,y)$ of \eqref{model:leader}--\eqref{model:follower} \citep{Lozano2017,Liu2021}.

\begin{remark}
   	\citet{Biesinger2016} considered a special case of the \SCFLP where the leader and follower share the same set of potential facility locations, that is, $\J=\K$.
    \citet{Qi2017,Qi2024} further investigated this special case with additional constraints $y_j \leq 1 - x_j$, $j \in \J$, in the follower's problem to prohibit colocation between the leader's and follower's open facilities. 
    Notice that in the considered \SCFLP in \eqref{model:leader}--\eqref{model:follower}, we neither impose the restrictive assumption $\J=\K$ nor prohibit colocation between the leader's and follower's open facilities (in the case $\J \cap \K\neq \varnothing$), thereby allowing the follower to colocate their facilities with those of the leader to attract more market share \citep{Kucukaydin2012}.
\end{remark}

The bilevel programming problem \eqref{model:leader}--\eqref{model:follower} can be easily reformulated into a \roundtwo{max-min} problem.
Indeed, customers patronize \roundone{either} \roundone{the facilities} of the leader or \roundone{those of} the follower in the market.
In other words, summing up the objective functions \eqref{obj:leader} and \eqref{obj:follower} of the leader's and the follower's problems (at the optimal solutions $\hat{x}$ and $\hat{y}$) yields a constant: $\sum_{i \in \I} d_i$.
As a result, maximizing the market share of the follower is equivalent to minimizing the market share of the leader:
\begin{equation}\label{eq:leader_follower}
    \max_{y \in \Y} F(x,y) = \sum_{i \in \I} d_i - \min_{y \in \Y} L(x,y),
\end{equation}
where $\Y = \{ y \in \BIN^{|\K|} : \sum_{k \in \K} y_k = q \}$.
From this observation, the \SCFLP can be reformulated as the following \roundtwo{max-min} problem:
\begin{equation}\label{model:RO}
    z = \max_{x \in \X} \min_{y \in \Y} L(x,y),
\end{equation}
where $\X = \{ x \in \BIN^{|\J|} : \sum_{j \in \J} x_j = p \}$.

Unfortunately, problem \eqref{model:RO} is a max-min problem with a nonlinear objective function, making it difficult to solve directly.  
In the next section, we will develop a \VCG algorithm to find an optimal solution of problem \eqref{model:RO}.

\section{The \VCG algorithm}\label{sect:DVCG}

In this section, we attempt to develop an efficient algorithm to find an optimal solution of the \SCFLP.
We first equivalently reformulate the max-min problem \eqref{model:RO} as a maximization problem with exponential numbers of variables and constraints. 
To solve the problem, we develop a \VCG algorithm to solve the \SCFLP,
which is achieved under a master-separation problem framework.
In particular, the master problem considers a subset of the follower's solutions, and solving it provides a valid upper bound for the \SCFLP and a leader's solution that defines the separation problem.
Given a solution of the master problem, the separation problem provides a valid lower bound for the \SCFLP and finds a new follower's solution to enhance the master problem (when needed).
The algorithm iteratively solves the master and separation problems until the two bounds converge.
We provide the algorithmic details of solving the master and separation problems, and discuss the connection between the proposed \VCG algorithm and the state-of-the-art \DCG algorithm of \citet{Qi2024}.

\subsection{The underlying formulation}\label{sect:formulation_frame}
We first derive a maximization problem for the \SCFLP, which is equivalent to the max-min problem \eqref{model:RO}.
To proceed, let $\I_1,\I_2,\ldots,\I_m$ be a partition of the customer set $\I$, that is, $\I_\ell \neq \varnothing$ for $\ell \in [m] :=\{1,2,\ldots,m\}$, $\I_\ell \cap \I_\tau = \varnothing$ holds for any $\ell, \tau \in [m]$ with $\ell \neq \tau$, and $\I = \cup_{\ell=1}^m  \I_{\ell}$. 
The objective function $L(x,y)$ is separable with respect to the partition $\{\I_\ell\}_{\ell \in [m]}$:
\begin{equation*}
    L(x,y) = \sum_{\ell \in [m]} \sum_{i \in \I_\ell} d_i L_i(x,y),
\end{equation*}
where $\{L_i(x,y)\}_{i \in \I}$ are defined in \eqref{Ldef}.
Using this separability, problem \eqref{model:RO} can be written as 
\begin{equation}\label{maxmin}
	\tag{\SCFLP}
    \begin{aligned}
        z= \max_{x \in \X} \min_{y \in \Y} \sum_{\ell \in [m]} \sum_{i \in \I_\ell} d_i L_i(x,y).
    \end{aligned}
\end{equation}
We introduce a continuous variable $\theta$ to characterize the objective function $\min_{y \in \Y} \sum_{\ell \in [m]} \sum_{i \in \I_\ell} d_i L_i(x,y)$ of problem \eqref{maxmin} and 
continuous variables $\lambda_\ell^y$ for $\ell \in [m]$ and $y \in \Y$ to characterize the nonlinear function $\sum_{i \in \I_\ell} d_i L_i(x,y)$.
Then, rewriting problem \eqref{maxmin} in the hypograph form of the inner minimization problem $\min_{y \in \Y} \sum_{\ell \in [m]} \sum_{i \in \I_\ell} d_i L_i(x,y)$, we obtain
\begin{subequations}\label{model:hypo}
    \begin{align}
        z = \max_{x\in \X, \,\theta, \,\lambda}~~ & \theta \\
        \sto~~~~~ & \lambda_\ell^y \leq \sum_{i \in \I_\ell} d_i L_i(x,y), ~\forall~ \ell \in [m], ~y \in \Y, \label{eq:CRG_nonlinear} \\
        & \theta \leq \sum_{\ell \in [m]} \lambda_\ell^y, ~\forall~ y \in \Y. \label{eq:CRG_leq} 
    \end{align}
\end{subequations}

Observe that different partitions may lead to different forms of \eqref{model:hypo}.
Indeed, the way we partition $\I$ plays an important role in the number of variables and the complexity of the nonlinear constraints \eqref{eq:CRG_nonlinear}.
On one hand, the number of variables in problem \eqref{model:hypo} is $m |\Y|+|\J|+1$, and thus, 
the larger the partition size $m$, the larger the number of variables.
On the other hand, with a large partition size $m$, the cardinalities $|\I_\ell|$ for $\ell \in [m]$ are likely to be small, and the nonlinear constraints \eqref{eq:CRG_nonlinear} tend to be \emph{simple}.
This kind of hierarchy is crucial for the efficiency of the upcoming \VCG algorithm, where the nonlinear constraints \eqref{eq:CRG_nonlinear} are linearized by a set of \OA ~\roundone{cuts}.

\subsection{The algorithmic framework}\label{sect:algo_frame}
Problem \eqref{model:hypo} is an \MINLP problem that can be solved to optimality using off-the-shelf \MINLP solvers such as \xpress and \gurobi. 
However, due to the huge exponential numbers of variables and constraints (as the size of $\Y$ could be exponentially large), the above approach can only solve small-scale instances.
To bypass the difficulty, let us consider the following problem defined by a subset $\Y' \subseteq \Y$, which we call the \emph{master problem}:
\begin{equation}\label{model:hypo_master}
	\tag{$\MP(\Y')$}
    \begin{aligned}
        \max_{x \in \X, \,\theta, \,\lambda}~~ & \theta \\
        \sto~~~~~ & \lambda_\ell^y \leq \sum_{i \in \I_\ell} d_i L_i(x,y), ~\forall~ \ell \in [m], ~y \in \Y',  \\
        & \theta \leq \sum_{\ell \in [m]} \lambda_\ell^y, ~\forall~ y \in \Y'. 
    \end{aligned}
\end{equation}
Compared to problem \eqref{model:hypo}, only small subsets of the $\lambda$ variables and the constraints in \eqref{eq:CRG_nonlinear} \roundone{and \eqref{eq:CRG_leq}} are considered in problem \eqref{model:hypo_master}.
Moreover, the following lemma demonstrates that the optimal value of problem \eqref{model:hypo_master} is able to provide a valid upper bound for problem \eqref{maxmin}.
\begin{lemma}\label{ub}
  	Let $\Y' \subseteq \Y$, $\hat{\theta}$ be the optimal value of problem \eqref{model:hypo_master}, and $z$ be the optimal value of problem \eqref{maxmin}.
    Then, $\hat{\theta} \geq z$.
\end{lemma}
\begin{proof}
	Problem \eqref{model:hypo_master} is equivalent to 
	\begin{equation*}
		\begin{aligned}
			\max_{x \in \X} \min_{y \in \Y'} \sum_{\ell \in [m]} \sum_{i \in \I_\ell} d_i L_i(x,y).
		\end{aligned}
	\end{equation*}
	Thus, 
    \begin{equation*}
        \hat{\theta} \overset{(a)}{=} \max_{x \in \X} \min_{y \in \Y'} \sum_{\ell \in [m]} \sum_{i \in \I_\ell} d_i L_i(x,y) \overset{(b)}{\geq}  \max_{x \in \X} \min_{y \in \Y} \sum_{\ell \in [m]} \sum_{i \in \I_\ell} d_i L_i(x,y) = z,
    \end{equation*}
	where (a) follows from the fact that $\hat{\theta}$ is the optimal value of problem \eqref{model:hypo_master}, and (b) follows from 
    \begin{equation*}
        \qquad\qquad\qquad\qquad
        \min_{y \in \Y'} \sum_{\ell \in [m]} \sum_{i \in \I_\ell} d_i L_i(x,y)\geq \min_{y \in \Y} \sum_{\ell \in [m]} \sum_{i \in \I_\ell} d_i L_i(x,y), ~\forall~ x \in \X. 
        \qedhere
    \end{equation*}
\end{proof}

Solving problem \eqref{model:hypo_master} provides a solution $\hat{x}$ to the leader (that defines the strategy for opening the facilities). 
The follower then takes action to minimize the leader's market share by solving the following \emph{separation problem}:
\begin{equation}\label{sp}\tag{\text{SP}($\hat{x}$)} 
	\begin{aligned}
		Q(\hat{x}) = \min_{y \in \Y}\sum_{\ell \in [m]} \sum_{i \in \I_\ell} d_i L_i(\hat{x},y).
	\end{aligned}
\end{equation}
Let $\hat{y}$ be an optimal solution of problem \eqref{sp}.
Clearly, the point $(\hat{x}, \hat{y})$ is a feasible solution of problem \eqref{maxmin}, that is, 
$$\hat{x}\in \X,~\hat{y} \in \arg \min_{y \in \Y} \sum_{\ell \in [m]} \sum_{i \in \I_\ell} d_i L_i(\hat{x},y).$$
Thus, we can derive a lower bound $Q(\hat{x})$ for problem \eqref{maxmin}.
\begin{lemma}\label{lb}
	\roundone{Let $\hat{x} \in \X$, $Q(\hat{x})$ be defined as in \eqref{sp}, and $z$ be the optimal value of problem \eqref{maxmin}. Then, $Q(\hat{x}) \leq z$.}
\end{lemma}

\cref{ub,lb} provide a hint for the algorithmic design for solving problem \eqref{maxmin}.
Specifically, we can first choose a subset $\Y' \subseteq \Y$ and solve the master problem \eqref{model:hypo_master}\footnote{\roundtwo{For any $i\in \I$, by the definition of $L_i(x,y)$ in \eqref{Ldef} and the fact that $L_i(x,y) \leq 1$ for all $x\in \X$ and $y\in \Y$, we have $\theta\leq \sum_{i\in\I}d_i L_i(x,y) \leq \sum_{i\in\I}d_i =: D$.
Therefore, we can enforce $\theta\leq D$ in the master problem \eqref{model:hypo_master}, which avoids unboundedness when $\Y'=\varnothing$.}} 
to obtain an optimal solution $(\hat{x}, \hat{\theta}, \hat{\lambda})$ and an upper bound $\UB$ for problem \eqref{maxmin} (i.e.,  $\UB=\hat{\theta}$). 
Using the solution $\hat{x}$, we can define a separation problem \eqref{sp} and solve it to obtain an optimal solution $\hat{y}$ and a lower bound $\LB$ for problem \eqref{maxmin} (i.e., $\LB= \sum_{\ell \in [m]} \sum_{i \in \I_\ell} d_i L_i(\hat{x},\hat{y})$). 
Then, one of the two cases must happen: (i) $\UB=\LB$, or (ii) $\UB > \LB$.
In case (i), we can use \cref{ub,lb} to conclude that {$(\hat{x}, \hat{y})$ is an optimal solution of problem \eqref{maxmin}.}
In case (ii), it follows $\hat{\theta} = \UB > \LB = \sum_{\ell \in [m]} \sum_{i \in \I_\ell} d_i L_i(\hat{x},\hat{y})$. 
In such a case, we can enlarge $\Y'$ by adding the new point $\hat{y}$, and add variables $\{\lambda_\ell^{\hat{y}}\}_{\ell \in [m]}$ and the following constraints
\begin{equation}\label{eq:1}
    \begin{aligned}
        & \lambda_\ell^{\hat{y}} \leq \sum_{i \in \I_\ell} d_i L_i(x,\hat{y}), ~\forall~ \ell \in [m],\\
        & \theta \leq \sum_{\ell \in [m]} \lambda_\ell^{\hat{y}},
    \end{aligned}
\end{equation}
into the master problem to cut off $(\hat{x}, \hat{\theta}, \hat{\lambda})$. 
The tightened master problem \eqref{model:hypo_master} is solved again, and 
the procedure is repeated until case (i) happens.
The overall algorithm is summarized in \cref{algo:CRG}.
Note that during the iterative procedure, 
new variables $\{\lambda_\ell^{\hat{y}}\}_{\ell \in [m]}$ and constraints \eqref{eq:1} are added to the master problem \eqref{model:hypo_master}, and therefore, we refer to the above algorithm as the \VCG algorithm.

\begin{figure}
    \renewcommand{\footnoterule}{} \begin{algorithm}[H]
        \caption{The \VCG algorithm}\label{algo:CRG}
        \DontPrintSemicolon
        Initialize $\Y' \leftarrow \varnothing$, $\UB \leftarrow +\infty$, and $\LB \leftarrow -\infty$; \;
        \Repeat{$\UB=\LB$}
        {
            Solve the master problem \eqref{model:hypo_master} to obtain an optimal solution $(\hat{x}, \hat{\theta}, \hat{\lambda})$; \;
            Update $\UB \leftarrow \min\{\UB, \hat{\theta}\}$; \; 
            Solve the separation problem \eqref{sp} to obtain an optimal solution $\hat{y}$ and the optimal value $Q(\hat{x})=\sum_{\ell \in [m]} \sum_{i \in \I_\ell} d_i L_i(\hat{x},\hat{y})$; \;
            Update $\LB \leftarrow \max\{\LB, Q(\hat{x})\}$; \;
            Enlarge $\Y' \leftarrow \Y' \cup \{\hat{y}\}$; \;
            Add variables $\{\lambda_\ell^{\hat{y}}\}_{\ell \in [m]}$ and constraints \eqref{eq:1} into the master problem \eqref{model:hypo_master}; \;
        }
    \end{algorithm}
\end{figure}

\subsection{Theoretical analysis}\label{sect:theory}

\roundone{Letting $(\hat{x}, \hat{\theta}, \hat{\lambda})$ be an optimal solution} of problem \eqref{model:hypo_master}, then
for any ${y} \in \Y'$, aggregating constraints $\hat{\lambda}_\ell^{{y}} \leq \sum_{i \in \I_\ell} d_i L_i(\hat{x},{y})$ for all $\ell \in [m]$ and $\hat{\theta} \leq \sum_{\ell \in [m]} \hat{\lambda}_\ell^{{y}}$ in problem \eqref{model:hypo_master} yields $\hat{\theta} \leq \sum_{\ell \in [m]} \sum_{i \in \I_\ell} d_i L_i(\hat{x},{y})$.
On the other hand, if $ \UB > \LB $ \roundtwo{after step 6 of \cref{algo:CRG}}, then $\hat{\theta} = \UB > \LB \geq \sum_{\ell \in [m]} \sum_{i \in \I_\ell} d_i L_i(\hat{x},\hat{y})$, and therefore,
the optimal solution $\hat{y}$ of problem \eqref{sp} satisfies $\hat{y} \notin \Y'$.
This implies that for every single iteration of \cref{algo:CRG}, either 
(i) $\UB = \LB$ and we can stop with an optimal solution of problem \eqref{maxmin}, or
(ii) $\UB > \LB$ and we can enlarge $\Y'$ by adding a new point $\hat{y} \notin \Y'$.
This, together with the fact that \roundone{the number of points in $\Y$ is finite}, implies that 
\begin{proposition}\label{finiteness}
	The \VCG algorithm terminates in \roundone{at most $|\Y|$} iterations with an optimal solution of problem \eqref{maxmin}.
\end{proposition}

\roundone{Using} the following \cref{tmppro}, \cref{algo:CRG} can be terminated earlier with the guarantee that an optimal solution of problem \eqref{maxmin} has been identified.

\begin{proposition}\label{tmppro}
    Let {$(\hat{x}, \hat{\theta}, \{\hat{\lambda}^y\}_{y \in \Y'})$} be an optimal solution of problem \eqref{model:hypo_master}, and let $\hat{y}$ be an optimal solution of problem \eqref{sp}.
    For $\bar{\Y}\subseteq \Y$ with $\hat{y}\in \bar{\Y}$ and $\Y' \subseteq \bar{\Y}$, if $\hat{x}$ can define an optimal solution (namely, {$(\hat{x},\bar{\theta},\{\bar{\lambda}^y\}_{y \in \bar{\Y}})$}) of problem $(\MP(\bar{\Y}))$,
    then \roundone{$\bar{\theta}=z$ and} $(\hat{x},\hat{y})$ is an optimal solution of problem \eqref{maxmin}.
\end{proposition}
\begin{proof}  
    From $\bar{\Y}\subseteq \Y$, \cref{ub}, and the fact that $\bar{\theta}$ is the optimal value of problem $(\MP(\bar{\Y}))$, we have 
    \begin{equation}\label{tmpeq1}
    	\bar{\theta} \geq z,
    \end{equation}
    where $z$ is the optimal value of problem \eqref{maxmin}.
    Since $\hat{y} \in \bar{\Y}$, it follows $\bar{\theta} \leq \sum_{\ell \in [m]} \bar{\lambda}_\ell^{\hat{y}}$ and $\bar{\lambda}_\ell^{\hat{y}} \leq \sum_{i \in \I_\ell} d_i L_i(\hat{x}, \hat{y})$ for all $\ell \in [m]$, and thus,
    \begin{equation}\label{tmpeq2}
        \bar{\theta}
        \leq \sum_{\ell \in [m]} \bar{\lambda}_\ell^{\hat{y}} 
        \leq \sum_{\ell \in [m]} \sum_{i \in \I_\ell} d_i L_i(\hat{x}, \hat{y}) \overset{(a)}{\leq} z,
    \end{equation}
    where (a) follows from the fact that $\hat{x} \in \X$ (as $(\hat{x},\bar{\theta},\bar{\lambda})$ is an optimal solution of problem $(\MP(\bar{\Y}))$) and $\hat{y}$ is an optimal solution of problem \eqref{sp}.
   	Combining \eqref{tmpeq1} and \eqref{tmpeq2} yields $\bar{\theta}
   	= \sum_{\ell \in [m]} \sum_{i \in \I_\ell} d_i L_i(\hat{x}, \hat{y})= z$, and thus,
    $(\hat{x},\hat{y})$ is an optimal solution of problem \eqref{maxmin}.
\end{proof}
\noindent Let $\X^t= \{x^1, x^2, \ldots, x^t\}$ and $\Y^t = \{ y^1, y^2,\ldots,y^t \}$ be the sets of solutions collected at steps $3$ and $5$ of \cref{algo:CRG} until iteration $t$, and 
$x^{t+1}$ be the solution in iteration $t+1$ (i.e., $x^{t+1}$ can define an optimal solution of problem $(\MP({\Y^t}))$).
\cref{tmppro} implies that \cref{algo:CRG} can be terminated immediately if $x^{t+1} = x^r $ holds for some $r \in [t]$.
Indeed, if $x^{t+1} = x^r $, then $x^r$ can define an optimal solution of problem $(\MP({\Y^t}))$, which, together with \cref{tmppro} and the fact that $y^r$ is an optimal solution of problem $(\text{SP}(x^r))$, implies that $(x^r,y^r)$ is an optimal solution of problem \eqref{maxmin}. As a result, we can terminate \cref{algo:CRG} when $x^{t+1}\in \X^t$.

\roundone{
It would be interesting to ask whether the worst-case iteration complexity of \cref{algo:CRG} in \cref{finiteness} can be further improved.
The following theorem answers this question.
The proof can be found in \cref{sect:proof}.
\begin{Theorem}\label{prop:example}
	There exists an example of the \SCFLP such that 
	\begin{list}{}
    {
		\setlength{\leftmargin}{2em}\setlength{\labelwidth}{1.5em}\setlength{\labelsep}{0.5em}\renewcommand{\makelabel}[1]{\makebox[\labelwidth][l]{#1}}}
		\item[\rm{(i)}] $|\Y|$ grows exponentially with the number of the follower's potential locations;
		\item[\rm{(ii)}] for any proper subset $\Y'\subsetneqq \Y$, the optimal value of the master problem \eqref{model:hypo_master} is strictly greater than that of problem \eqref{maxmin}.
	\end{list}
\end{Theorem}
\noindent \cref{prop:example} implies that in the worst case, at each iteration of \cref{algo:CRG}, $\UB > z \geq \LB$ if $\Y' \subsetneqq \Y$, and therefore the stopping criterion of \cref{algo:CRG} is not satisfied.
Moreover, the termination condition given in \cref{tmppro} cannot be satisfied (as otherwise, $\bar{\theta}=z$ must hold, a contradiction with \cref{prop:example} (ii)).
Therefore, in the worst case, \cref{algo:CRG} requires exactly $|\Y|$ iterations, which may grow exponentially with the number of the follower's potential locations, for the termination.}

\roundone{
\cref{prop:example} (ii) also demonstrates that in the worst case, for any proper subset $\Y'\subsetneqq \Y$, there exists a gap between the master problem \eqref{model:hypo_master} and the original problem \eqref{maxmin}, and therefore solving problem \eqref{model:hypo_master} and the subsequent separation problem \eqref{sp} cannot guarantee to obtain an optimal solution of problem \eqref{maxmin}.
This result further implies that
in an iterative framework for solving the \SCFLP, where $\Y'$ is initially chosen as $\varnothing$ and at most one point in $\Y$ is added at each iteration, up to (the potentially exponential number of) $|\Y|$ iterations may be required for the termination (regardless of the rule used to select the point in $\Y$ to enlarge $\Y'$).

Despite the negative worst-case result in \cref{prop:example}, our empirical study in \cref{sect:computationalresults} shows that on a testbed of benchmark instances in the literature, the \VCG algorithm generally converges in only a few iterations.
Moreover, at each iteration of \cref{algo:CRG},}
we can obtain an improved upper bound in step $4$, a new feasible solution $(\hat{x}, \hat{y})$ of problem \eqref{maxmin} in step $5$, and an improved lower bound in step $6$. 
Thus, although \cref{algo:CRG} is designed to find a global solution of problem \eqref{maxmin}, it can, however, return a feasible solution of problem \eqref{maxmin} with a (possible) optimality guarantee even if a limited budget of computational time is set in prior.
Indeed, it can usually return a high-quality feasible solution within a reasonable period of time; see \cref{sect:computationalresults} further ahead.

\subsection{Solving the master problem and the separation problem}\label{row-column}

In each iteration of \cref{algo:CRG}, we need to solve the master problem \eqref{model:hypo_master} and the separation problem \eqref{sp}, which are all \MINLP problems and could be computationally challenging.
To address this difficulty, we will reformulate the two problems as \MILP problems so that they can be solved via sophisticated \LP-based \BnC algorithms.

\subsubsection{Separation problem}\label{sect:sepa}
We first discuss the solution approach for the separation problem \eqref{sp}.
Observe that 
\begin{equation*}
    \begin{aligned}
        \min_{y \in \Y}\sum_{\ell \in [m]} \sum_{i \in \I_\ell} d_i L_i(\hat{x},y) = \sum_{i \in \I} d_i - {\max_{y \in \Y} \sum_{i \in \I} d_i F_i(\hat{x}, y)},
    \end{aligned}
\end{equation*} 
where for $i \in \I$, $F_i({x},y)$ is defined in \eqref{Fdef}.
Thus, solving problem \eqref{sp} is equivalent to solving the following problem:
\begin{equation}\label{model:static}
    \begin{aligned}
        \max_{y \in \Y} \sum_{i \in \I} d_i F_i(\hat{x}, y).
    \end{aligned}
\end{equation}
We note that the maximization problem \eqref{model:static} is a static \CFLP, which has been widely investigated in the literature; see \citet{Benati2002,Haase2014,Ljubic2018,Mai2020,Mendez2025} among many of them.
Here, we follow \citet{Ljubic2018,Mai2020} to reformulate \eqref{model:static} as an \MILP formulation based on \roundtwo{outer approximation (\OA) cuts} and solve it using an \LP-based \BnC algorithm \citep{Ljubic2018}.
In particular, let
\begin{equation}\label{model:hypo_sepa}
	{\max\limits_{y \in \Y,\, \eta} \left\{ \sum_{i \in \I} d_i \eta_i \,:\, \eta_i \leq F_i(\hat{x}, y), ~\forall~ i \in \I \right\}}
\end{equation} 
be the hypograph form of problem \eqref{model:static}.
For any $\bar{y} \in \Y$, since the functions $\{F_i(\hat{x}, y)\}_{i \in \I}$ are concave and differentiable in $y $, we can bound $\{F_i(\hat{x}, y)\}_{i \in \I}$ by their first-order linear approximation, obtaining the so-called \OA cuts:
\begin{equation}\label{eq:sepa_OA}
	\eta_i \leq F_i(\hat{x}, \bar{y}) + \sum_{k \in \K} \frac{\partial F_i(\hat{x}, \bar{y})}{\partial y_k} (y_k - \bar{y}_k),~\forall~i \in \I, ~\bar{y} \in \Y,
\end{equation}
where $[\frac{\partial F_i(\hat{x}, \bar{y})}{\partial y_1}, \ldots, \frac{\partial F_i(\hat{x}, \bar{y})}{\partial y_{|\K|}}]$ is the gradient of $F_i(\hat{x}, y)$ at $\bar{y}$, computed as 
\begin{equation*}
	\frac{\partial F_i(\hat{x}, \bar{y})}{\partial y_k} = \frac{v_{ik} \cdot \sum_{j \in \J} w_{ij} \hat{x}_j}{\left( \sum_{j \in \J} w_{ij} \hat{x}_j+ \roundone{\sum_{k'\in\K} v_{ik'} \bar{y}_{k'}} \right)^2},~\forall~k \in \K.
\end{equation*}
Substituting the nonlinear constraints $\{ \eta_i \leq F_i (\hat{x}, y) \}_{i \in \I}$ with the \OA cuts, we obtain an equivalent \MILP formulation:
\begin{equation}\label{SP_MILP}
	{\max\limits_{y \in \Y,\, \eta} \left\{ \sum_{i \in \I} d_i \eta_i \,:\, \eqref{eq:sepa_OA} \right\}}.
\end{equation} 
Problem \eqref{SP_MILP} can be solved by an \LP-based \BnC algorithm where the exponential family of \OA cuts \eqref{eq:sepa_OA} is separated at the integral points encountered in the search tree. 
For more details, we refer to \citet{Ljubic2018}.

\begin{remark}\label{remark1}
To prevent the unboundedness of the problem arising in the \BnC algorithm when no \OA cuts \eqref{eq:sepa_OA} are enforced in problem \eqref{SP_MILP}, we can enforce upper bounds on variables $\{\eta_i\}_{i \in \I}$.
In particular, let $\{ \sigma_i(1), \sigma_i(2), \ldots, \sigma_i(|\K|) \}$ be a permutation of $\K$ such that $v_{i\sigma_i(1)} \geq v_{i\sigma_i(2)} \geq \cdots \geq v_{i\sigma_i(|\K|)}$. Then, 
\begin{equation*}
	F_i(\hat{x}, y) = \frac{\sum_{k \in \K} v_{ik} y_k}{\sum_{j \in \J} w_{ij} \hat{x}_j+\sum_{k \in \K} v_{ik} y_k} \overset{(a)}{\leq}  \frac{\sum_{\tau=1}^q v_{i\sigma_i(\tau)}}{\sum_{j \in \J} w_{ij} \hat{x}_j+\sum_{\tau=1}^q v_{i\sigma_i(\tau)}}= \eta^{U}_i, 
\end{equation*}
where (a) follows from $y_k \in \{0,1\}$ for $k \in \K$ with $\sum_{k \in \K} y_k = q$.
As a result, we can enforce $\{\eta_i \leq \eta_i^U\}_{i \in \I}$ in problem \eqref{SP_MILP} to upper bound variables $\{\eta_i\}_{i \in \I}$.
\end{remark}

\roundone{
In the above approach, we solve the separation problem \eqref{sp} exactly to certify whether there exists a solution $\hat{y} \in \Y$ satisfying $\hat{\theta} > \sum_{\ell\in [m]} \sum_{i\in \I_\ell} d_i L_i(\hat{x},\hat{y})$.
In addition to this exact approach, we can also use an inexact approach where  problem \eqref{sp} is first solved approximately to find a solution $\bar{y} \in \Y$ satisfying
$ \hat{\theta} > \sum_{\ell\in [m]} \sum_{i\in \I_\ell} d_i L_i(\hat{x},\bar{y})$,
by using, e.g., the greedy procedure \citep{Benati2002};
if such a solution cannot be found, problem \eqref{sp} is then solved exactly. 
With this inexact approach, less computational effort may be spent in solving the separation problem \eqref{sp} and \cref{algo:CRG} can still return an optimal solution of problem \eqref{maxmin}.
However, unlike $(\hat{x},\hat{y})$, which is a feasible solution of problem \eqref{maxmin},
$(\hat{x}, \bar{y})$ is not necessarily feasible for problem \eqref{maxmin}.
Therefore, we cannot update the lower bound $\LB$ in step 6 of \cref{algo:CRG}.
This weakness may lead to an increased number of iterations before \cref{algo:CRG} terminates (as termination requires $\LB = \UB$, and $\LB$ cannot be updated in this case) and result in larger master problems \eqref{model:hypo_master}, which are much more computational demanding to solve.
Consequently, the inexact approach may deteriorate the overall computational efficiency of \cref{algo:CRG}; see \cref{sect:inexact} for an empirical evaluation of this.
}

\subsubsection{Master problem}\label{sect:master}
Next, we attempt to solve the master problem \eqref{model:hypo_master}.
To proceed, observe that the nonlinear functions $\{\sum_{i\in \I_\ell}d_i L_i(x,y)\}_{\ell \in [m],\, y \in \Y'}$ 
in problem \eqref{model:hypo_master} are concave and differentiable in $x$, 
and therefore, a similar \LP-based \BnC algorithm of solving the separation problem \eqref{sp} can be applied to solve the master problem \eqref{model:hypo_master}. 
In particular, we can approximate the nonlinear constraints 
$\{\lambda_\ell^y \leq \sum_{i \in \I_\ell}d_i L_i(x,y)\}_{\ell \in [m],\, y \in \Y'}$ in problem \eqref{model:hypo_master} by the following \OA cuts: 
\begin{equation}\label{eq:master_OA}
	\lambda_\ell^y \leq \sum_{i \in \I_\ell} d_i L_i(\bar{x}, y) + \sum_{i \in \I_\ell} \sum_{j \in \J} d_i \frac{\partial L_i(\bar{x},y)}{\partial x_j} (x_j - \bar{x}_j), ~\forall~ \ell \in [m], ~\bar{x} \in \X, ~y \in \Y',
\end{equation} 
where 
\begin{equation*}
	\frac{\partial L_i(\bar{x},y)}{\partial x_j} = \frac{w_{ij} \cdot \sum_{k \in \K} v_{ik} y_k}{\left( \roundone{\sum_{j' \in \J} w_{ij'} \bar{x}_{j'}}+\sum_{k \in \K} v_{ik} y_k \right)^2},~\forall~ i \in \I_\ell,~j \in \J,
\end{equation*}
and derive an equivalent \MILP formulation 
\begin{equation}\label{MP_MILP}
	\max_{x \in \X,\, \theta,\, \lambda} \left\{ \theta \,:\, \theta \leq \sum_{\ell \in [m]} \lambda_\ell^y, ~\forall~ y \in \Y',~\eqref{eq:master_OA} \right\}.
\end{equation}
Similar to problem \eqref{SP_MILP}, problem \eqref{MP_MILP} can then be solved by an \LP-based \BnC algorithm in which the exponential family of \OA cuts \eqref{eq:master_OA} is separated on the fly.

\begin{remark}
	In analogy to \cref{remark1}, we can derive upper bounds for variables $\{\lambda_{\ell}^y \}_{\ell \in [m],~y \in \Y'}$ to avoid unboundedness of the master problem \eqref{MP_MILP} encountered during the \BnC algorithm.
	In particular, let $y \in \Y'$ and $\{\sigma_i(1), \sigma_i(2), \ldots, \sigma_i(|\J|)\}$ be a permutation of $\J$ such that $w_{i\sigma_i(1)} \geq w_{i\sigma_i(2)} \geq \cdots \geq w_{i\sigma_i(|\J|)}$. Then, 
	\begin{align*}
		& \max_{x \in \X} L_i(x, y) 
		= \max_{x \in \X} \frac{\sum_{j \in \J} w_{ij} x_j}{\sum_{j \in \J} w_{ij} x_j+\sum_{k \in \K} v_{ik} y_k} 
		{=} \frac{\sum_{\tau=1}^p w_{i\sigma_i(\tau)}}{\sum_{\tau=1}^p w_{i\sigma_i(\tau)}+\sum_{k \in \K} v_{ik} y_k}
		= \Lambda_i^y, \\
		& 	\lambda_\ell^y 
		\leq \max_{x \in \X} \sum_{i \in \I_\ell} d_i L_i(x,y) 
		\leq \sum_{i \in \I_\ell} d_i \max_{x \in \X} L_i(x,y)= \sum_{i \in \I_\ell} d_i \Lambda_i^{y}.
	\end{align*}
    Therefore, we can enforce $\{\lambda_\ell^y \leq \sum_{i \in \I_\ell} d_i \Lambda_i^{y}\}_{\ell \in [m], ~y \in \Y'}$ in problem \eqref{MP_MILP}.
\end{remark}

\roundone{
As discussed in \cref{sect:formulation_frame}, the partition $\{\I_1,\ldots,\I_m\}$ plays an important role in the problem size and the complexity of the nonlinear constraints of the underlying formulation \eqref{model:hypo}.
Here, we investigate another effect of the partition of $\I$, that is, how different partitions of $\I$ affect the computational efficiency of solving the \MILP formulation of the master problem \eqref{MP_MILP}.
To proceed, we introduce the notion of a finer partition.
The partition $\{\I_\ell\}_{\ell\in [m]}$ is called a \emph{finer} partition with respect to a partition $\{\C_h\}_{h\in [n]}$ of $\I$ if and only if for any $h \in [n]$, there exists $\CS \subseteq [m]$ such that $\C_h = \cup_{\ell\in \CS} \I_\ell$.}
\roundone{
Let
\begin{equation}\label{MP2}
	\max_{x \in \X,\, \theta,\, \lambda} \left\{ \theta \,:\, \theta \leq \sum_{h \in [n]} \lambda_h^y, ~\forall~ y\in \Y', ~\eqref{eq:master_OA2} \right\},
\end{equation}
be the \MILP formulation of the master problem induced by the partition $\{\C_h\}_{h\in [n]}$,
where
\begin{equation}\label{eq:master_OA2}
    \lambda_h^y \leq \sum_{i \in \C_h} d_i L_i(\bar{x}, y) + \sum_{i \in \C_h} \sum_{j \in \J} d_i \frac{\partial L_i(\bar{x},y)}{\partial x_j} (x_j - \bar{x}_j), ~\forall~ h\in [n], ~\bar{x}\in \X, ~y\in \Y'.
\end{equation}
Compared with problem \eqref{MP2}, problem \eqref{MP_MILP} could be more computational solvable by an \LP-based \BnC algorithm due to the following two advantages.  
First, for a given point $(\bar{x}, \bar{\theta}, \bar{\lambda})$ encountered in the \BnC algorithm of solving the master problem \eqref{MP_MILP}, we can add up to $m$ \OA cuts for a point $y \in \Y'$.
This is in contrast to the \BnC algorithm of solving the master problem \eqref{MP2}, where only $n$ \OA cuts ($n \leq m$) can be added for a point $y \in \Y'$.
This enables to approximate the nonlinear function $L(x,y)$ more quickly, thereby accelerating the convergence of the \BnC algorithm (especially for the case when $m$ is large).
}

\roundone{
Second, as shown in the following theorem, problem \eqref{MP_MILP} can provide a tighter \LP relaxation bound than problem \eqref{MP2}; the strong \LP relaxation plays an important role in the computational efficiency of solving an \MILP problem using an \LP-based branch-and-cut algorithm \citep{confortiIntegerProgramming2014}.
\begin{Theorem}\label{prop:stronger}
    Let $\{\I_\ell\}_{\ell\in[m]}$ and $\{\C_{h}\}_{h\in [n]}$ be two partitions of $\I$, and suppose $\{\I_\ell\}_{\ell\in[m]}$ is a finer partition with respect to $\{\C_{h}\}_{h\in [n]}$.
    Then, the \LP relaxation of problem \eqref{MP_MILP} induced by $\{\I_\ell\}_{\ell\in[m]}$ is stronger than that of problem \eqref{MP2} induced by $\{\C_{h}\}_{h\in [n]}$.
\end{Theorem}
\begin{proof}
    Let $\CS_1,\ldots,\CS_n$ be subsets of $[m]$ such that $\C_h = \cup_{\ell\in \CS_h} \I_\ell$ for all $h\in [n]$.
    As $\{\I_\ell\}_{\ell\in[m]}$ and $\{\C_h\}_{h\in[n]}$ form partitions of $\I$,  $\{\CS_h\}_{h\in[n]}$ must be a partition of $[m]$.
    For any feasible solution $(\hat{x}, \hat{\theta}, \{\hat{\lambda}_\ell^y\}_{\ell\in [m],\,y\in \Y'})$ of the \LP relaxation of problem \eqref{MP_MILP}, let $\bar\lambda_{h}^y := \sum_{\ell\in \CS_h} \hat{\lambda}_{\ell}^y$ for $h\in [n]$ and $y\in \Y'$.
    Clearly, we have 
    $
        \hat{\theta} 
        \leq \sum_{\ell\in [m]} \hat{\lambda}_\ell^y 
        = \sum_{h\in [n]} \sum_{\ell\in \CS_h} \hat{\lambda}_\ell^y 
        = \sum_{h\in [n]} \bar{\lambda}_h^y
    $ for all $y\in \Y'$.
    In addition, for any $h\in [n]$, $\bar{x}\in \X$, and $y\in \Y'$,
    aggregating the corresponding inequalities in \eqref{eq:master_OA} for $\ell\in \CS_h$  yields inequality \eqref{eq:master_OA2}.
    Thus,  $(\hat{x},\hat{\theta},\{\bar{\lambda}_h^y\}_{h\in [n],\,y\in \Y'})$ is a feasible solution of the \LP relaxation of problem \eqref{MP2}.
    This shows that the \LP relaxation of problem \eqref{MP_MILP} induced by $\{\I_\ell\}_{\ell\in[m]}$ is stronger than that of problem \eqref{MP2} induced by $\{\C_{h}\}_{h\in [n]}$.
\end{proof}
\noindent The following example proves that problem \eqref{MP_MILP} can yield a strictly tighter \LP bound than problem \eqref{MP2}.}

\roundone{
\begin{example}\label{example1}
Consider an example of the \SCFLP with $\I=\J=\{1,2\}$, $\K=\{1\}$, $p=q=1$, $(d_1,d_2)=(1,1)$,
$(w_{11}, w_{12}, w_{21}, w_{22}) = (3,1,1,3)$, and 
$(v_{11}, v_{21}) = (1,1)$.
Let $\Y'=\{(1)\}$ be the subset that defines the master problem \eqref{model:hypo_master}.
Then, for the partition $\{\{1,2\}\}$, the \LP relaxation of problem \eqref{MP2} reduces to
\begin{equation}\label{coarser}
	\begin{aligned}
		\max_{x,\,\theta,\,\lambda}
        \biggl\{
		&\theta \,:\,
		\theta\leq \lambda,~
		\lambda\leq \frac{13}{16}+\frac{7}{16}x_1+\frac{13}{16}x_2,~
		\lambda\leq \frac{13}{16}+\frac{13}{16}x_1+\frac{7}{16}x_2,~
        \\
        & \hspace*{14em}~~~~
		x_1+x_2=1,~
		x \in [0,1]^2
		\biggr\}.
	\end{aligned}
\end{equation}For the partition $\{\{1\},\{2\}\}$, the \LP relaxation of problem \eqref{MP_MILP} reduces to
{\small
\begin{equation}\label{finer}
    \begin{aligned}
        &\max_{x,\,\theta,\,\lambda}
        \left\{
        \theta \,:\,
        \theta\leq \lambda_1 + \lambda_2,~
        \lambda_1\leq \frac{9}{16}+\frac{3}{16}x_1+\frac{1}{16}x_2,~ 
        \lambda_1\leq \frac{1}{4}+\frac{3}{4}x_1+\frac{1}{4}x_2,\right.\\
        & \left.\qquad \qquad\,\lambda_2\leq \frac{1}{4}+\frac{1}{4}x_1+\frac{3}{4}x_2,\,
        \lambda_2\leq \frac{9}{16}+\frac{1}{16}x_1+\frac{3}{16}x_2,\,
        x_1+x_2=1,\,
        x \in [0,1]^2 \right\}.
    \end{aligned}
\end{equation}}Solving problem \eqref{finer} returns 
an optimal solution $(x^*, \theta^*, \lambda^*)$, where $x^*=(\frac{1}{2},\frac{1}{2})$, $\theta^*=\frac{11}{8}$, and $\lambda^*=(\frac{11}{16},\frac{11}{16})$, with an objective value of $\frac{11}{8}$;
solving problem \eqref{coarser} returns an optimal solution
$(\hat{x},\hat{\theta},\hat{\lambda})$, where $\hat{x}=(\frac{1}{2},\frac{1}{2})$ and $\hat{\theta}=\hat{\lambda}=\frac{23}{16}$, with an objective value of $\frac{23}{16} > \frac{11}{8}$.
This shows that problem \eqref{MP_MILP} with partition $\{\I_\ell\}_{\ell\in[m]}$ can yield a strictly tighter \LP relaxation bound than that of problem \eqref{MP2} with its coarser counterpart partition $\{\C_{h}\}_{h\in [n]}$.
\end{example}
}

In summary, the manner of approximating the nonlinear function $L(x,y)$ more quickly and the stronger \LP relaxation bound enable the \BnC algorithm based on {problem} \eqref{MP_MILP} to perform better than that based on {problem} \eqref{MP2}.
This provides a useful insight into the practical implementation of the proposed \VCG algorithm---a partition  $\{\I_\ell\}_{\ell\in [m]}$ of $\I$ with small $|\I_\ell|$ (e.g., $|\I_{\ell}|=1$) for $\ell\in [m]$ may result in better computational performance, especially for instances where solving the master problem is computational demanding;
\roundtwo{see \cref{appendix:C} for empirical results to verify this statement.}

\subsubsection{Two acceleration techniques}\label{sect:tech}

{\noindent\bf Feasible solutions to initialize the master and separation problems}\\[3pt]
\indent The main computational cost of implementing \cref{algo:CRG} is to repeatedly solve the separation problem \eqref{sp} and the master problem \eqref{model:hypo_master}, or equivalently, their \MILP formulations \eqref{SP_MILP} and \eqref{MP_MILP}.
Observe that the current separation problem (respectively, the current master problem) is highly related to the previously solved separation problems (respectively, the previously solved master problems). 
Indeed, for the separation problem, only the objective function is changed while the feasible region remains unchanged; for the master problem, only new variables $\{\lambda_\ell^{\hat{y}}\}_{\ell \in [m]}$ (for a fixed $\hat{y}$) and related constraints \eqref{eq:1} are introduced while the other components are maintained.
This opens up the possibility of exploiting these relations to avoid solving the two problems from scratch, thereby speeding up the solution process of solving the two problems.
In particular, we can provide (high-quality) feasible solutions, derived from the optimal solutions collected in previous iterations, to the \BnC algorithms of solving formulations \eqref{SP_MILP} and \eqref{MP_MILP}, as to provide 
lower bounds that help prune the unpromising nodes in the search tree.
To be specific, for the separation problem \eqref{sp}, as each $y \in \Y'$ is a feasible solution, we can choose the one that provides the best lower bound:
\begin{equation*}
	\bar{y} \in \arg \max_{y \in \Y'} \sum_{i \in \I} d_i F_i(\hat{x}, y), 
\end{equation*}
and use the feasible solution $(\bar{y},\bar{\eta})$ to initialize the \MILP formulation \eqref{SP_MILP}, where $\bar{\eta}_i = F_i(\hat{x}, \bar{y})$ for $i \in \I$.
As for the master problem \eqref{model:hypo_master}, letting $\X^t = \{x^1,x^2,\ldots,x^t\}$ be the set of solutions collected at step $3$ of \cref{algo:CRG} until iteration $t$ and 
\begin{equation*}
    \bar{x} \in \arg\max_{x \in \X^t} \min_{y \in \Y'} \sum_{\ell \in [m]} \sum_{i \in \I_\ell} d_i L_i(x,y),
\end{equation*}
then the point $(\bar{x}, \bar{\theta}, \{\bar{\lambda}^y\}_{y \in \Y'})$ with 
\begin{equation*}
	\left\{  
	\begin{aligned}
		& \bar{\theta} = \min_{y \in \Y'} \sum_{\ell \in [m]} \sum_{i \in \I_\ell} d_i L_i(\bar{x},y), \\
		& \bar{\lambda}_{\ell}^{y} = \sum\limits_{i \in \I_\ell} d_i L_i(\bar{x},y), ~\forall~ \ell \in [m], ~y \in \Y',
	\end{aligned}
	\right.
\end{equation*}
is a feasible solution that provides a lower bound to the \MILP formulation \eqref{MP_MILP}.

\begin{remark}
    For the master problem \eqref{MP_MILP}, we can also add $\theta \leq \UB$ to obtain an upper bound, where $\UB$ is obtained at step $4$ of \cref{algo:CRG}. 
    However, as stated in \citet{Chen2024}, adding $\theta \leq \UB$ to an \MILP problem would induce high dual degeneracy in its \LP relaxation, affecting the branching decision and cutting plane generation in a \BnC algorithm.
    Our preliminary experiments also confirmed this.
  	Therefore, we do not add $\theta \leq \UB$ to problem \eqref{MP_MILP}.
\end{remark}

{\noindent\bf A two-stage approach to implement the \BnC algorithms}\\[3pt]
\indent To further improve the efficiency of the \BnC algorithms of solving the master and separation problems, we follow \citet{Bodur2017,Fischetti2016} to implement a two-stage approach.
In the first stage, we solve the \LP relaxation of problem \eqref{SP_MILP} or \eqref{MP_MILP} to collect effective \OA cuts. 
\roundone{For problem \eqref{SP_MILP}, we initially create its \LP relaxation without \OA cuts.}
Then, the \LP relaxation is solved via a cutting plane algorithm, where the \OA cuts \roundone{given in \eqref{eq:sepa_OA}} are separated on the fly.
\roundone{Specifically, let $(\hat{y},\hat{\eta})$ be an optimal solution of the \LP relaxation and $k_1,k_2,\ldots,k_{|\K|}$ be a permutation of $\K$ such that $\hat{y}_{k_1}\geq \hat{y}_{k_2} \geq \cdots \geq \hat{y}_{k_{|\K|}}$.}
\roundone{To derive valid \OA cuts, we construct a point $\bar{y} \in \Y$ by setting $\bar{y}_k = 1$ for $k\in \{k_1,\ldots,k_q\}$ and $\bar{y}_k = 0$ otherwise.
We add the \OA cuts corresponding to point $\bar{y}$ to the \LP relaxation if they are violated by the optimal solution $(\hat{y},\hat{\eta})$.}
The procedure is repeated until no more violated \OA cuts are found.
At the end of the first stage, all constructed cuts saturated by the final optimal solution of the \LP relaxation are added as constraints to \roundone{problem \eqref{SP_MILP}}.
\roundone{A similar procedure is applied to collect effective \OA cuts in the first stage of solving problem \eqref{MP_MILP}.}
The resulting problem is served as the initial problem for the second stage and is solved by the standard \BnC algorithm.
The purpose of implementing the first stage is that by using effective \OA cuts to initialize the problem in the second stage, modern \BnC solvers like \cplex and \gurobi can generate more internal cuts and perform more variable fixings, thereby improving the overall performance.

\subsection{Comparison with the state-of-the-art \DCG algorithm of \citet{Qi2024}}\label{sect:DCG}

Next, we compare the proposed \VCG algorithm with the state-of-the-art \DCG algorithm of \citet{Qi2024} for solving the \SCFLP.
To proceed, let us introduce a continuous variable $\theta$ capturing the optimal value of
\roundone{problem $\min_{y\in \Y} L(x,y)$},
and reformulate problem \eqref{model:RO} as an \MINLP problem 
\begin{equation}\label{model:delayed}
	\max_{x \in \X,\, \theta} \biggl\{ \theta \,:\, \theta \leq L(x,y), ~\forall~ y \in \Y \biggr\}.
\end{equation}
To solve problem \eqref{model:delayed}, 
\citet{Qi2024} used a \DCG algorithm based on \OA cuts corresponding to the nonlinear constraints $\{ \theta \leq L(x,y) \}_{y \in \Y}$:
\begin{equation}\label{eq:DCG_OA}
	\theta \leq L(\bar{x},y) + \sum_{j \in \J} \frac{\partial L(\bar{x},y)}{\partial x_j} (x_j - \bar{x}_j),~\forall~ \bar{x} \in \X, ~y \in \Y,
\end{equation}
where 
\begin{equation*}   
	\frac{\partial L(\bar{x},y)}{\partial x_j} = \sum_{i \in \I} \frac{d_i w_{ij} \cdot \sum_{k \in \K} v_{ik} y_k}{\left( \roundone{\sum_{j' \in \J} w_{ij'} \bar{x}_{j'}}+\sum_{k \in \K} v_{ik} y_k \right)^2},~\forall~j \in \J.
\end{equation*}
The \DCG algorithm of \citet{Qi2024} is an \LP-based \BnC algorithm where the exponential family of \OA cuts \eqref{eq:DCG_OA} is separated on the fly\footnote{\citet{Qi2024} also applied the submodular cuts \citep{Nemhauser1981} to further strengthen the formulation based on \OA cuts and improve the overall performance of the \BnC algorithm.}.

To analyze the relationship between the proposed \VCG algorithm and the \DCG algorithm of \citet{Qi2024}, let us consider a special case, which is based on problem \eqref{model:hypo} with $m = 1$ and $\I_1 = \I$.
In this case, variables $\{\lambda_1^y\}_{y \in \Y}$ can be substituted with variable $\theta$, and thus, problem \eqref{model:hypo} is equivalent to problem \eqref{model:delayed}.
As such, in this special case, the \VCG algorithm can be regarded as the cutting plane approach of the \DCG algorithm, where in each iteration we use a \BnC algorithm to solve an \MILP reformulation of the master problem 
$\max_{x \in \X, \, \theta} \{ \theta \,: \, \theta \leq L(x,y),~\forall~ y \in \Y'\}$:
\begin{equation}\label{model:DCG_master}
 	\begin{aligned}
 		& \max_{x \in \X,\, \theta}~~ \theta \\
        & ~~~\sto~~ \theta \leq L(\bar{x},y) + \sum_{j \in \J} \frac{\partial L(\bar{x},y)}{\partial x_j} (x_j - \bar{x}_j), ~\forall~ \bar{x} \in \X, ~y \in \Y',
 	\end{aligned}
\end{equation}
and enlarge $\Y'$ (or equivalently, add \OA cuts in \eqref{eq:DCG_OA} corresponding to the newly added point $\hat{y}$) when needed.
In the context of solving static \CFLP{s}, \citet{Mai2020} showed that the cutting plane approach of the \DCG algorithm is competitive with the \BnC approach of the \DCG algorithm.  
In \cref{sect:VCG_DCG_EA}, we will further conduct experiments to compare the two approaches in the context of solving \SCFLP{s}. 

For the general case with arbitrary positive $m$, 
\roundone{the nonlinear constraints in {the underlying formulation \eqref{model:hypo}} of the proposed \VCG algorithm are much simpler than those in the underlying formulation  {\eqref{model:delayed}} of the \DCG algorithm, especially when $m$ is large.
Due to this advantage, the master problem \eqref{MP_MILP} is more computational solvable than the master problem \eqref{model:DCG_master}.
Indeed, the master problem \eqref{model:DCG_master} can be viewed as the master problem \eqref{MP_MILP} with partition $\{\I\}$, {a coarser partition of $\{\I_\ell\}_{\ell\in [m]}$}.
Therefore, as discussed in the last paragraph of \cref{sect:master}, 
solving the master problem \eqref{MP_MILP} by an \LP-based \BnC algorithm admits two favorable advantages.
First, as a corollary of \cref{prop:stronger}, we obtain that 
\begin{corollary}\label{corol}
    The \LP relaxation of the master problem \eqref{MP_MILP} is stronger than that of the master problem \eqref{model:DCG_master}.
\end{corollary}
\noindent Second, for a point $y \in \Y'$, we can generate up to $m$ \OA cuts in the \BnC algorithm of solving the master problem \eqref{MP_MILP}, whereas only a single \OA cut is generated in the \BnC algorithm of solving the master problem \eqref{model:DCG_master}.
Due to the computational efficiency of solving the master problem \eqref{MP_MILP} over \eqref{model:DCG_master}, the proposed \VCG algorithm can usually achieve a much better overall performance over the \DCG algorithm; see \cref{sect:compare_VCG_DCG} further ahead.}

\section{Computational results}\label{sect:computationalresults}

In this section, we present computational results to demonstrate the effectiveness and efficiency of the proposed \VCG algorithm for solving the \SCFLP.
To do this, we first conduct computational experiments to compare the \VCG algorithm with the state-of-the-art \DCG algorithm of \citet{Qi2024} and the evolutionary algorithm of \citet{Biesinger2016}.
Then, we conduct a sensitivity analysis to evaluate the efficiency of the proposed \VCG algorithm under various parameter settings.

The \VCG algorithm was implemented in Julia $1.10.6$ using \cplex $22.1.0$ as the solver.
The parameters of \cplex were configured to run the code in a single-threaded mode with a time limit of $7200$ seconds and a relative \MIP gap tolerance of $0\%$.
To avoid numerical issues, we set the parameter 
\texttt{CPXPARAM\_MIP\_Tolerances\_Integrality} to $10^{-9}$.
Unless otherwise specified, other parameters in \cplex were set to their default values.
\roundtwo{Based on the analysis results in \cref{sect:master} and the computational results in \cref{appendix:C},
we set $\I_\ell = \{\ell\}$ for all $\ell \in [m]$ (i.e., the partition size is $|\I|$) in the \VCG algorithm.}
All computational experiments were performed on a cluster of Intel(R) Xeon(R) Gold 6140 CPU @ 2.30GHz computers.

\subsection{\roundtwo{Performance comparison with existing algorithms}}\label{sect:VCG_DCG_EA}
We first present computational results to compare the performance of the proposed \VCG algorithm with the state-of-the-art (exact) \DCG algorithm of \citet{Qi2024} and the (heuristic) evolutionary algorithm of \citet{Biesinger2016}.
We use the \SCFLP instances, which \roundone{were} investigated in \citet{Biesinger2014,Biesinger2016} and \roundone{are} available at \url{https://www.ac.tuwien.ac.at/research/problem-instances}. 
In these instances, each customer location corresponds to a potential facility location for the leader or the follower, that is, $\I = \J = \K$.
The number of customers $|\I|$ is chosen from $\{50, 100\}$.
The numbers of open facilities $p$ for the leader and $q$ for the follower are taken from $\{2,\ldots,10\}$ and $\{2,\ldots,5\}$, respectively.
Other parameters for the instances can be found in \citet{Biesinger2014,Biesinger2016}. 
In total, there are $36$ instances with $|\I| = 50$ and $|\I| = 100$, respectively.

\subsubsection{\roundtwo{Performance comparison with the DCG algorithm of \citet{Qi2024}}}\label{sect:compare_VCG_DCG}
We first compare the performance of the proposed \VCG algorithm with the state-of-the-art \DCG algorithm of \citet{Qi2024} for solving the \SCFLP.
In particular, we compare the performance of the following two settings:
\begin{itemize}
    \item[$\bullet$] \tbVCG : the \SCFLP is solved using the proposed \VCG algorithm, i.e., \cref{algo:CRG};
    \item[$\bullet$] \tbDCGBC : the \SCFLP is solved using the \DCG algorithm where a \BnC approach is implemented \citep{Qi2024}.
\end{itemize}
For comparison purposes, we also present the results of the cutting plane approach of the \DCG algorithm, denoted as \tbDCGCP; see \cref{sect:DCG}.

\begin{figure}[t]
	\centering
	\includegraphics[width=0.65\textwidth]{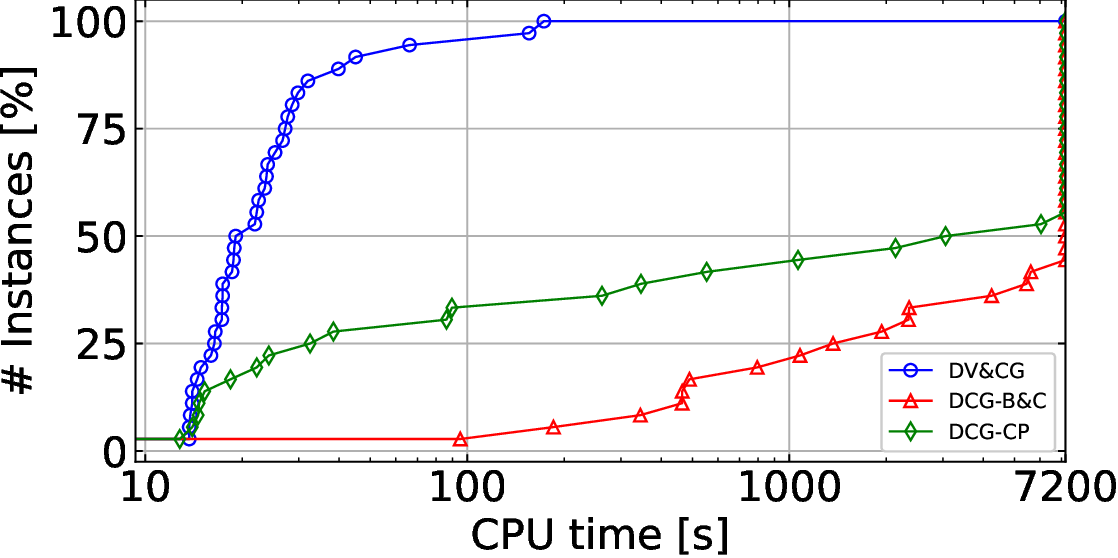}
	\caption{Performance profile of the total CPU time of settings \tbVCG, \tbDCGBC, and \tbDCGCP on instances with $|\I|=50$.}
	\label{fig:VCG_DCG}
\end{figure}

\cref{tbl:compare_50} summarizes the computational results of settings \tbVCG, \tbDCGBC, and \tbDCGCP on instances with $|\I|=50$.
For each setting, \roundtwo{we use the following notations to measure the performance.}
\roundtwo{
\begin{itemize}
    \item[$\bullet$] \tbT(\tbG): total CPU time in seconds (\tbT) if the instance can be solved within the time limit of $7200$ seconds and the percentage optimality gap (\tbG) otherwise. 
    The percentage optimality gap is defined as $\frac{{\tbUB-\tbLB}}{|{\tbUB}|} \times 100\%$, where $\tbUB$ and $\tbLB$ denote the upper bound and the lower bound obtained at the end of the time limit;
    \item[$\bullet$] \tbIT : number of iterations;
    \item[$\bullet$] \tbMT : CPU time in seconds spent in solving the master problem \eqref{MP_MILP} or \eqref{model:DCG_master};
    \item[$\bullet$] \tbST : CPU time in seconds spent in solving the separation problems \eqref{sp};
    \item[$\bullet$] \LPG : average percentage \LP relaxation gap of the master problem \eqref{MP_MILP} or \eqref{model:DCG_master}, computed as $\frac{\tbZLP-\tbZ}{\tbZ} \times 100\%$, where $\tbZ$ is the objective value of the optimal solution or the best incumbent of the master problem and $\tbZLP$ is the optimal value of the \LP relaxation of the master problem obtained at the end of the first stage;
    \item[$\bullet$] \tbSR : average number of separation rounds (i.e., the number of iterations) in the first stage of solving the master problem \eqref{MP_MILP} or \eqref{model:DCG_master}; see \cref{sect:tech}. 
    The number of separation rounds reflects the speed at which the nonlinear function $L(x,y)$ is approximated; the fewer the separation rounds, the more quickly $L(x,y)$ is approximated.
\end{itemize}
}
\noindent At the end of the table, we report the number of solved instances, average total CPU time, average percentage \LP relaxation gap, and average number of separation rounds.
In \cref{fig:VCG_DCG}, we additionally plot the performance profile of the total CPU time, as to intuitively compare the performance of settings \tbVCG, \tbDCGBC, and \tbDCGCP.

\begin{table}[!htbp]
    \caption{Performance comparison of settings \tbVCG, \tbDCGBC, and \tbDCGCP on instances with $|\I|=50$.}
    \label{tbl:compare_50}
    \setlength{\tabcolsep}{4pt} 
    \renewcommand{\arraystretch}{1.1} 
    \centering
    \small
    \begin{tabular}{l@{\hspace{0.1pt}}l llll >{\color{roundonecolor}}l >{\color{roundonecolor}}l ll llll >{\color{roundonecolor}}l >{\color{roundonecolor}}l}
        \toprule
        \multirow{2}{*}{$p$} & \multirow{2}{*}{$q$} & \multicolumn{6}{c}{\bf \tbVCG} & \multicolumn{2}{c}{\bf \tbDCGBC} & \multicolumn{6}{c}{\bf \tbDCGCP} \\\cmidrule(r){3-8} \cmidrule(r){9-10} \cmidrule(r){11-16}
        & & \tbT(\tbG) & \tbIT & \tbMT & \tbST & \LPG & \tbSR & \tbT(\tbG) & \tbST & \tbT(\tbG) & \tbIT & \tbMT & \tbST & \LPG & \tbSR \\\hline
        2   &   2 &     14.0 &      2 &      8.8 &      3.7 & 27.7 &  5 &    95.1 &     93.4 &    12.8 &      2 &      7.5 &      3.6 & 47.2 & 11 \\
        2   &   3 &     14.9 &      2 &      9.1 &      4.3 & 34.3 &  5 &   185.2 &    183.2 &    14.0 &      2 &      8.3 &      4.2 & 55.6 & 10 \\
        2   &   4 &     16.0 &      2 &      8.8 &      5.7 & 41.4 & 8 &   464.9 &    463.0 &    14.6 &      2 &      7.5 &      5.6 & 60.2 & 12 \\
        2   &   5 &     19.1 &      2 &      9.4 &      8.1 & 42.6 &  9 &   489.5 &    487.8 &    18.4 &      2 &      8.5 &      8.3 & 57.6 & 13 \\
        3   &   2 &     13.7 &      2 &      8.6 &      3.6 & 19.7 &  8 &   344.7 &    340.4 &    14.7 &      2 &      9.6 &      3.5 & 31.4 & 17 \\
        3   &   3 &     13.8 &      2 &      8.5 &      3.7 & 26.6 &  5 &   464.6 &    459.9 &    15.3 &      2 &     10.0 &      3.6 & 36.4 & 14 \\
        3   &   4 &     16.5 &      2 &     10.0 &      4.9 & 27.8 &  8 &  1367.0 &   1361.3 &    22.2 &      2 &     15.8 &      4.8 & 40.9 & 18 \\
        3   &   5 &     17.4 &      2 &     10.2 &      5.5 & 30.4 &  9 &  2355.1 &   2349.7 &    24.2 &      2 &     17.1 &      5.5 & 43.4 & 17 \\
        4   &   2 &     13.7 &      2 &      8.7 &      3.5 & 15.7 &  6 &   794.9 &    771.7 &    32.5 &      2 &     27.5 &      3.5 & 22.0 & 27 \\
        4   &   3 &     14.0 &      2 &      8.7 &      3.8 & 17.3 & 6 &  1079.4 &   1045.5 &    38.4 &      2 &     32.9 &      3.9 & 26.5 & 27 \\
        4   &   4 &     17.3 &      2 &     10.7 &      5.0 & 22.6 &  6 &  2344.8 &   2311.8 &    86.2 &      2 &     79.7 &      4.9 & 30.9 & 19 \\
        4   &   5 &     18.8 &      2 &     10.3 &      6.9 & 23.9 & 8 &  5451.4 &   5417.2 &    89.6 &      2 &     81.3 &      6.8 & 33.4 & 18 \\
        5   &   2 &     18.9 &      2 &     13.6 &      3.8 & 11.5 &  6 &  1935.6 &   1748.4 &   553.8 &      2 &    548.5 &      3.7 & 16.9 & 23 \\
        5   &   3 &     14.5 &      2 &      9.1 &      3.9 & 16.0 &  7 &  4247.0 &   3985.3 &   262.0 &      2 &    256.4 &      4.0 & 21.5 & 22 \\
        5   &   4 &     16.4 &      2 &     10.2 &      4.6 & 20.1 & 9 &   (2.3) &   6986.2 &   346.2 &      2 &    340.3 &      4.4 & 24.9 & 26 \\
        5   &   5 &     22.2 &      2 &     13.3 &      7.4 & 19.1 & 8 &   (8.6) &   7177.6 &  1064.1 &      2 &   1055.2 &      7.3 & 27.1 & 28 \\
        6   &   2 &     22.5 &      2 &     17.2 &      3.6 &  9.3 &  7 &  5620.0 &   4534.2 &  3055.7 &      2 &   3050.5 &      3.6 & 12.9 & 25 \\
        6   &   3 &     24.0 &      3 &     17.8 &      4.7 & 13.4 & 9 &   (2.2) &   6580.3 &  6045.7 &      3 &   6039.5 &      4.7 & 17.2 & 27 \\
        6   &   4 &     17.3 &      2 &     10.6 &      5.1 & 14.6 &  5 &   (4.4) &   7021.5 &  2136.8 &      2 &   2130.2 &      5.1 & 20.4 & 19 \\
        6   &   5 &     23.8 &      2 &     15.6 &      6.7 & 16.1 & 5 &   (8.6) &   7172.2 &   (0.1) &      3 &   7191.9 &      6.6 & 22.0 & 24 \\
        7   &   2 &     23.5 &      3 &     18.1 &      3.8 &  7.5 & 7 &   (2.3) &   6261.5 &   (0.5) &      3 &   7195.2 &      3.3 & 10.5 & 27 \\
        7   &   3 &     21.9 &      2 &     16.2 &      4.1 &  9.6 & 8 &   (3.8) &   6727.0 &  (35.7) &      2 &   7197.2 &      2.9 & 13.5 & 37 \\
        7   &   4 &     17.4 &      2 &     10.4 &      5.5 & 11.7 & 7 &   (5.1) &   7026.8 &  (42.4) &      2 &   7196.8 &      3.4 & 15.9 & 33 \\
        7   &   5 &     26.7 &      3 &     16.6 &      8.5 & 13.7 & 6 &   (6.7) &   7161.9 &  (47.7) &      2 &   7196.4 &      3.7 & 17.9 & 38 \\
        8   &   2 &     32.0 &      3 &     26.1 &      4.3 &  5.9 & 8 &   (2.6) &   6442.8 &  (25.1) &      2 &   7197.3 &      2.9 &  8.1 & 41 \\
        8   &   3 &     25.3 &      3 &     19.1 &      4.6 &  8.3 & 8 &   (3.6) &   6737.3 &  (32.8) &      2 &   7197.2 &      2.9 & 10.9 & 50 \\
        8   &   4 &     27.2 &      3 &     19.7 &      6.0 & 10.4 & 7 &   (5.3) &   7002.9 &  (39.3) &      2 &   7197.0 &      3.1 & 13.2 & 35 \\
        8   &   5 &     39.8 &      3 &     28.0 &     10.3 & 11.5 &  6 &   (6.1) &   7122.9 &  (44.5) &      2 &   7196.1 &      4.0 & 14.8 & 34 \\
        9   &   2 &     28.6 &      3 &     23.2 &      3.9 &  5.0 &  7 &   (2.1) &   6152.8 &  (22.7) &      2 &   7197.5 &      2.8 &  6.9 & 33 \\
        9   &   3 &     27.7 &      3 &     21.7 &      4.4 &  8.0 & 7 &   (3.5) &   6707.6 &  (30.1) &      2 &   7197.3 &      3.0 &  9.3 & 37 \\
        9   &   4 &     29.8 &      3 &     22.4 &      5.9 & 10.6 &  8 &   (5.0) &   7047.3 &  (36.3) &      2 &   7196.9 &      3.2 & 11.0 & 37 \\
        9   &   5 &     66.2 &      4 &     53.4 &     11.3 &  9.7 &  7 &   (6.1) &   7151.1 &  (41.5) &      2 &   7196.3 &      3.8 & 12.6 & 36 \\
        10  &   2 &    155.6 &      6 &    149.4 &      4.7 &  4.3 & 7 &   (2.3) &   6449.9 &  (21.1) &      2 &   7197.1 &      3.0 &  5.9 & 32 \\
        10  &   3 &     18.6 &      2 &     13.4 &      3.6 &  5.7 &  6 &   (3.0) &   6588.3 &  (28.0) &      2 &   7197.3 &      2.9 &  8.1 & 40 \\
        10  &   4 &     45.0 &      3 &     38.3 &      5.1 &  7.9 &  6 &   (4.4) &   7017.9 &  (34.0) &      2 &   7197.2 &      3.0 &  9.5 & 39 \\
        10  &   5 &    172.9 &      6 &    157.6 &     13.7 &  8.0 & 7 &   (5.7) &   7148.1 &  (38.6) &      2 &   7196.5 &      3.7 & 10.7 & 34 \\
        \hline
        \texttt{Sol.}     & &  36/36   &        &          &          &      &      & 15/36   &          & 19/36   &        &          &          &      &      \\
        \texttt{Ave.}     & &     30.8 &        &     23.7 &      5.5 & 16.3 &  7 &  4956.6 &  4701.0  &  3784.6 &        &   3779.7 &      4.1 & 23.0 & 27 \\
        \bottomrule
    \end{tabular}
\end{table}

We first compare the performance of settings \tbDCGBC and \tbDCGCP.
We observe from \cref{tbl:compare_50} that for instances with $p \leq 6$, \tbDCGCP outperforms \tbDCGBC in terms of computational efficiency. 
In particular, \tbDCGCP is able to solve $4$ more instances to optimality than \tbDCGBC, and the CPU times returned by \tbDCGCP are usually one order of magnitude smaller than those returned by \tbDCGBC.
The reason behind this is that using the \BnC approach of \citet{Qi2024}, 
the \DCG algorithm needs to solve a separation problem \eqref{SP_MILP} (which is an \MILP problem) to generate the \OA cuts \eqref{eq:DCG_OA} at the nodes in the search tree, which is  generally computational demanding, especially when the number of explored nodes is large.
For instances with $p \geq 7$, neither \tbDCGBC nor \tbDCGCP can solve them to optimality within the time limit of $7200$ seconds. 
Comparing the optimality gap \tbG, we observe that \tbG returned by \tbDCGCP is much larger than that returned by \tbDCGBC,
which is due to the fact that \tbDCGCP spends a significant amount of effort in solving the master problem \eqref{model:DCG_master}.
Indeed, for most cases, \tbDCGCP even failed to solve the master problem \eqref{model:DCG_master} with $|\Y'|=1$ within the time limit of $7200$ seconds.

The above disadvantage of \tbDCGCP (when solving \SCFLP instances with a large $p$) can be effectively bypassed by the proposed \VCG algorithm.
Indeed, we observe from column \tbMT that the computational efforts spent in solving the master problem \eqref{MP_MILP} (as required by \tbVCG) are significantly smaller than those spent in solving the master problem \eqref{model:DCG_master} (as required by \tbDCGCP).
The reasons are as follows. 
\roundtwo{
\begin{itemize}
    \item[(i)] As shown in column \LPG of \cref{tbl:compare_50}, the \LP relaxation gaps of the master problems in \tbVCG are fairly smaller than those of the master problems in \tbDCGCP.
    This is consistent with the result in \cref{corol}, where the \LP relaxation of the master problem \eqref{MP_MILP} is shown to be stronger than that of the master problem \eqref{model:DCG_master}.
    
    \item[(ii)] As observed in column \tbSR of \cref{tbl:compare_50}, the numbers of separation rounds returned by \tbVCG are generally smaller than those returned by \tbDCGCP.  
    This is due to the fact that in the \BnC algorithm of solving the master problem \eqref{model:DCG_master}, at most one \OA cut can be added for a fixed $y \in \Y'$, while in the \BnC algorithm of solving the master problem \eqref{MP_MILP}, up to $m$ cuts can be added for a fixed $y \in \Y'$.
\end{itemize}
}\noindent Due to \roundone{these two points, solving a master problem \eqref{MP_MILP} in \tbVCG is much more computational efficient than solving a master problem \eqref{model:DCG_master} in \tbDCGCP.
This is confirmed by the results on instances solved by both \tbDCGCP and \tbVCG,} where we observe that the numbers of iterations returned by \tbDCGCP and \tbVCG are identical, while the computational efforts spent in solving the master problem \eqref{MP_MILP} could be two orders of magnitude smaller than those spent in solving the master problem \eqref{model:DCG_master}.
Due to this advantage, the overall performance of the proposed \VCG algorithm is significantly better than that of the \DCG algorithm of \citet{Qi2024} (using a \BnC approach or a cutting plane approach).
Overall, \tbVCG is able to solve all $36$ instances to optimality, while \tbDCGBC and \tbDCGCP solve only $15$ and $19$ instances, respectively.
The average total CPU time is reduced from $4956.6$ seconds (for \tbDCGBC) and $3784.6$ seconds (for \tbDCGCP) to $30.8$ seconds. 
The computational efficiency of \tbVCG is more intuitively depicted in \cref{fig:VCG_DCG}, where we observe that the blue-circle line corresponding to \tbVCG is much higher than the red-triangle and green-diamond lines corresponding to \tbDCGBC and \tbDCGCP, respectively.

\subsubsection{\roundtwo{Performance comparison with the evolutionary algorithm of \citet{Biesinger2016}}}
\label{sect:VCG_EA}

Next, we present computational results to demonstrate the effectiveness of the proposed \VCG algorithm over the state-of-the-art evolutionary algorithm of \citet{Biesinger2016} (denoted by \tbEA).
Detailed computational results on instances with $|\I|=100$ under settings \tbVCG and \tbEA are presented in \cref{tbl:compare_100}.
For setting \tbVCG, we report under column $z$ the objective value of the optimal solution or the best incumbent.
For setting \tbEA, we present the objective value of the best heuristic solution ($z$) reported by \citet{Biesinger2016}. 
Note that ``--'' under column $z$ of setting \tbEA denotes that the evolutionary algorithm failed to find a feasible solution; see \citet{Biesinger2016}. 
For comparison purposes, we present the CPU time (\tbT) of the evolutionary algorithm, reported by \citet{Biesinger2016}\footnote{The results were taken from \citet{Biesinger2016}, where experiments were performed on a single core of an Intel Xeon Quadcore with 2.54 GHz. The related \MILP problems were solved by CPLEX $12.5$.}.

\begin{table}[!htbp]
    \caption{Performance comparison of settings \tbVCG and \tbEA on instances with $|\I|=100$.
    ``--'' under column $z$ of setting \tbEA denotes that the evolutionary algorithm failed to find a feasible solution.}
    \label{tbl:compare_100}
    \setlength{\tabcolsep}{8pt} 
    \renewcommand{\arraystretch}{1.08} 
    \centering
    \small
    \begin{threeparttable}
    \begin{tabular}{ll lllll ll}
        \toprule
        \multirow{2}{*}{$p$} & \multirow{2}{*}{$q$} & \multicolumn{5}{c}{\bf \tbVCG} & \multicolumn{2}{c}{\bf \tbEA} \\ \cmidrule(r){3-7} \cmidrule(r){8-9}
        &  & \tbT(\tbG) & \tbIT & $z$ & \tbMT & \tbST & \tbT & $z$ \\\hline
        2   &   2 &     44.0 &      2 & $ 279.000^{\better,\STAR} $ &     22.4 &     19.8 &   600.0 &    278.736 \\
        2   &   3 &     54.5 &      2 & $ 220.623^{\better,\STAR} $ &     22.9 &     29.8 &    27.0 &         -- \\
        2   &   4 &    158.8 &      4 & $ 182.971^{\better,\STAR} $ &     44.2 &    112.8 &    38.0 &         -- \\
        2   &   5 &    567.1 &      8 & $ 155.268^{\better,\STAR} $ &    270.4 &    294.9 &    44.0 &         -- \\
        3   &   2 &     57.8 &      3 & $ 337.377^{\better,\STAR} $ &     29.3 &     26.8 &   625.0 &    337.228 \\
        3   &   3 &     46.3 &      2 & $ 279.000^{\STAR} $ &     25.7 &     18.8 &  6397.0 &    279.000 \\
        3   &   4 &     68.9 &      3 & $ 238.081^{\better,\STAR} $ &     32.3 &     34.9 &    83.0 &         -- \\
        3   &   5 &     78.6 &      2 & $ 207.186^{\better,\STAR} $ &     14.2 &     62.5 &   112.0 &         -- \\
        4   &   2 &    290.1 &      4 & $ 374.425^{\STAR} $ &    257.4 &     30.9 &   674.0 &    374.425 \\
        4   &   3 &    110.8 &      3 & $ 319.819^{\STAR} $ &     84.5 &     24.5 &  3956.0 &    319.819 \\
        4   &   4 &     73.0 &      2 & $ 279.000^{\better,\STAR} $ &     38.1 &     33.2 &   126.0 &         -- \\
        4   &   5 &    116.3 &      3 & $ 246.205^{\better,\STAR} $ &     58.2 &     56.4 &   212.0 &         -- \\
        5   &   2 &   1034.7 &      5 & $ 401.781^{\STAR} $ &    991.7 &     41.3 &   505.0 &    401.781 \\
        5   &   3 &     93.9 &      2 & $ 350.814^{\better,\STAR} $ &     74.0 &     18.2 &  2703.0 &    349.793 \\
        5   &   4 &     77.7 &      2 & $ 311.710^{\better,\STAR} $ &     40.9 &     35.0 &   157.0 &         -- \\
        5   &   5 &     67.5 &      2 & $ 279.000^{\better,\STAR} $ &     21.4 &     44.4 &   194.0 &         -- \\
        6   &   2 &    (0.1) &      8 & 421.091 &   7139.9 &     59.9 &   586.0 &    421.091 \\
        6   &   3 &   5955.7 &      7 & $ 374.089^{\better,\STAR} $ &   5858.1 &     95.9 &  2777.0 &    373.836 \\
        6   &   4 &    395.3 &      3 & $ 336.464^{\better,\STAR} $ &    330.9 &     62.6 &   242.0 &         -- \\
        6   &   5 &    235.6 &      2 & $ 304.838^{\better,\STAR} $ &    180.3 &     53.6 &   300.0 &         -- \\
        7   &   2 &    (0.3) &      7 & $ 436.378^{\better} $ &   7171.8 &     47.6 &   440.0 &    436.123 \\
        7   &   3 &    (0.2) &      7 & $ 392.536^{\better} $ &   7109.4 &     91.0 &  2658.0 &    391.894 \\
        7   &   4 &   2623.1 &      5 & $ 357.067^{\better,\STAR} $ &   2496.8 &    124.6 &   267.0 &         -- \\
        7   &   5 &   1132.8 &      3 & $ 326.510^{\better,\STAR} $ &   1045.6 &     85.5 &   300.0 &         -- \\
        8   &   2 &    (0.4) &      5 & $ 448.608^{\better} $ &   7170.2 &     29.7 &   440.0 &    448.192 \\
        8   &   3 &    (0.4) &      5 &  407.555 &   7194.4 &     53.3 &  3148.0 &    407.765 \\
        8   &   4 &    (0.2) &      5 & $ 373.857^{\better} $ &   7115.6 &     83.5 &   300.0 &         -- \\
        8   &   5 &    934.2 &      3 & $ 345.052^{\better,\STAR} $ &    817.8 &    114.7 &   300.0 &         -- \\
        9   &   2 &    (0.7) &      4 &  457.908 &   7178.8 &     20.9 &   529.0 &    458.905 \\
        9   &   3 &    (0.2) &      5 & $ 420.894^{\better} $ &   7144.9 &     54.2 &  2424.0 &    420.305 \\
        9   &   4 &    (0.1) &      5 & $ 388.758^{\better} $ &   7083.0 &    116.0 &   300.0 &         -- \\
        9   &   5 &   1323.1 &      3 & $ 361.063^{\better,\STAR} $ &   1091.5 &    229.8 &   300.0 &         -- \\
        10  &   2 &    (0.8) &      4 &  466.525 &   7180.9 &     17.9 &   416.0 &    467.055 \\
        10  &   3 &    (0.3) &      4 & $ 431.683^{\better} $ &   7159.6 &     39.3 &  2670.0 &    431.578 \\
        10  &   4 &    (0.3) &      5 & $ 400.549^{\better} $ &   7049.9 &    149.4 &   300.0 &         -- \\
        10  &   5 &    (0.2) &      5 & $ 374.104^{\better} $ &   6858.8 &    619.0 &   300.0 &         -- \\
        \hline
        \texttt{Sol.}     & &  23/36   &        &          &          &          &  --   &           \\
        \texttt{Ave.}     & &   3031.7 &        &          &   2955.7 &     84.2 &   984.7 &            \\
        \bottomrule
    \end{tabular}
    \begin{tablenotes}[flushleft]
    \footnotesize
    \item[\better] Instances in \citet{Biesinger2016}
        \roundone{for which \tbVCG found a better solution than \tbEA.}
    \item[\STAR] Instances in \citet{Biesinger2016}
        \roundone{for which \tbVCG proved optimality.}
    \end{tablenotes}
\end{threeparttable}
\end{table}

As shown in \cref{tbl:compare_100}, the proposed \VCG algorithm can find an optimal solution for $23$ instances within the time limit of $7200$ seconds, and is able to return a feasible solution with an optimality gap less than $1\%$ for the remaining $13$ instances. 
In sharp contrast, the evolutionary algorithm proposed by \citet{Biesinger2016} is only able to identify feasible solutions for $17$ instances and the solution quality is usually outperformed by the proposed \VCG algorithm. 
This demonstrates that the proposed \VCG algorithm is indeed capable of finding high-quality feasible (even optimal) solutions for the \SCFLP, as compared with the evolutionary algorithm of \citet{Biesinger2016}.
It is worthwhile remarking that for the first time, we provide better feasible solutions for $28$ instances out of $36$ instances, and prove optimality for $23$ instances. 
In \cref{tbl:compare_100}, we mark instances with a better feasible solution by superscript ``$\better$'' and instances with an optimal solution by superscript ``$\STAR$''.

\subsection{Performance analysis of the proposed \VCG algorithm}
In this subsection, we perform a sensitivity analysis of the proposed \VCG algorithm under various parameter settings of \SCFLP{s}. 
To do this, we compare the performance of solving \SCFLP instances with various problem parameters including 
(i) the problem sizes,
(ii) the types of choice model (i.e., the MNL and gravity choice models), and 
(iii) the numbers of open facilities for the leader and the follower. 
We use a procedure following the settings in \citet{Kucukaydin2012,Biesinger2016,Gentile2018,Qi2024} to generate a testset of \SCFLP instances.
Specifically, the locations of customers and potential facilities are randomly selected from the integral coordinates on a $[0,50]\times[0,50]$ region on the plane.
The number of customers $|\I|$ and the numbers of potential facilities $|\J|$ and $|\K|$ are set to be identical, taken from $\{50,100,200\}$.
The numbers of open facilities $p$ and $q$ are chosen from $\{2,4,6,8\}$.
We apply the MNL choice model in \citet{Qi2024} and the gravity choice model in \citet{Biesinger2016} to determine the attractiveness. 
Under the MNL choice model in \citet{Qi2024}, the attractiveness is set to $w_{ij} = \exp(-0.1 h_{ij})$ and $v_{ik} = \exp(-0.1 h_{ik})$, where $h_{ij}$ and $h_{ik}$ denote the Euclidean distances between customer $i \in \I$ and facility $j \in \J$ and $k \in \K$, respectively.
Under the gravity choice model in \citet{Biesinger2016}, the attractiveness is determined by $w_{ij} = \frac{1}{h_{ij}+1}$ and $v_{ik} = \frac{1}{h_{ik}+1}$.
For each $|\I|$, $p$, $q$, and choice model, we generate $10$ instances by randomly selecting the locations of customers and potential facilities, and thus in total, there are $960$ \SCFLP instances in the testbed.

\subsubsection{Effect of different problem sizes}
\begin{figure}[!h]
    \centering
	\subfloat{\includegraphics[width=.47\textwidth]{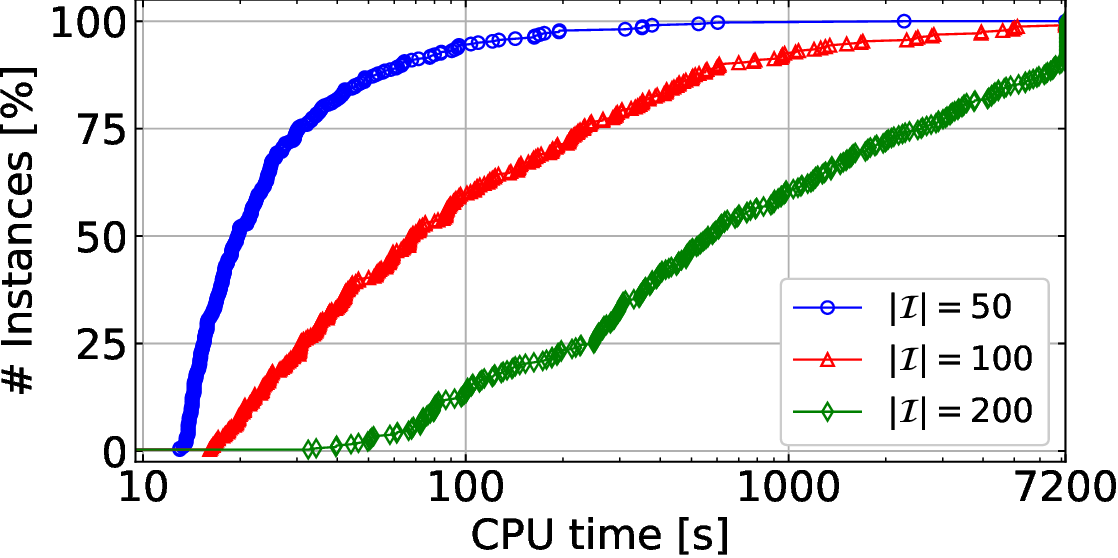}}
	\hfill
    \subfloat{\includegraphics[width=.47\textwidth]{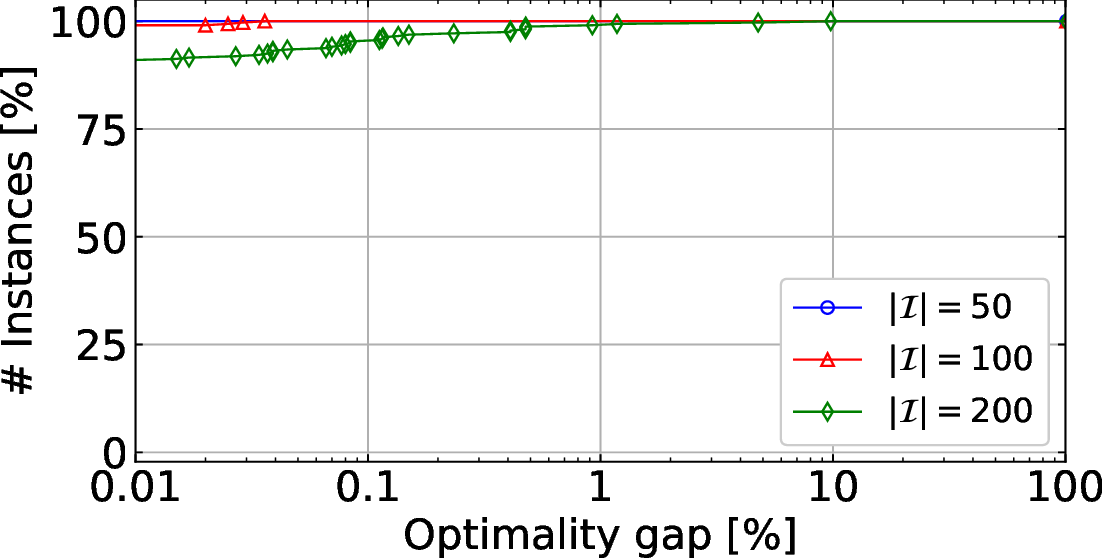}}
    \caption{Performance profiles of the CPU time and optimality gaps returned by \tbVCG: grouped by the problem sizes.}
    \label{fig:size}
\end{figure}

First, we investigate the effect of the problem size on the performance of setting \tbVCG.
\cref{fig:size} depicts the performance profiles of the CPU time and optimality gaps on instances with different problem sizes.
We observe that the CPU time increases as the problem size increases.
This is quite intuitive as a larger problem size leads to a larger search space and a large relaxation problem, thereby requiring more computational efforts in the \BnC algorithms in solving the master and separation problems.
Nevertheless, for instances with the size $|\I|=200$, more than $90\%$ of the instances can be solved to optimality within the time limit of $7200$ seconds; 
for the unsolved instances, \tbVCG is usually able to return a feasible solution with an optimality gap less than $1\%$.
These results highlight the efficiency of using the proposed \VCG algorithm to solve \SCFLP instances with a large problem size.

\subsubsection{Effect of the types of choice model}
\begin{figure}[!h]
    \centering
	\subfloat{\includegraphics[width=.47\textwidth]{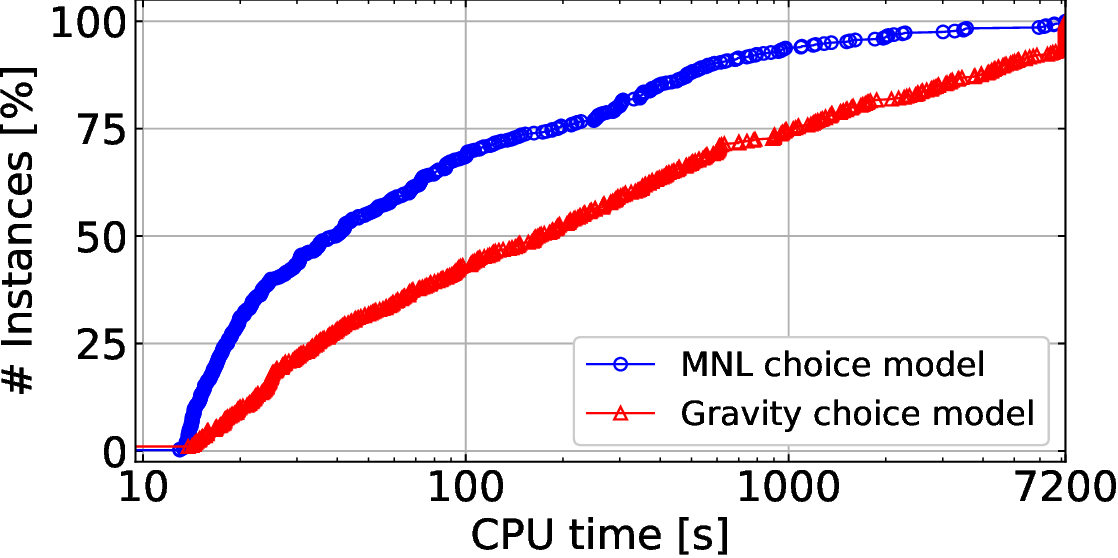}}
	\hfill
    \subfloat{\includegraphics[width=.47\textwidth]{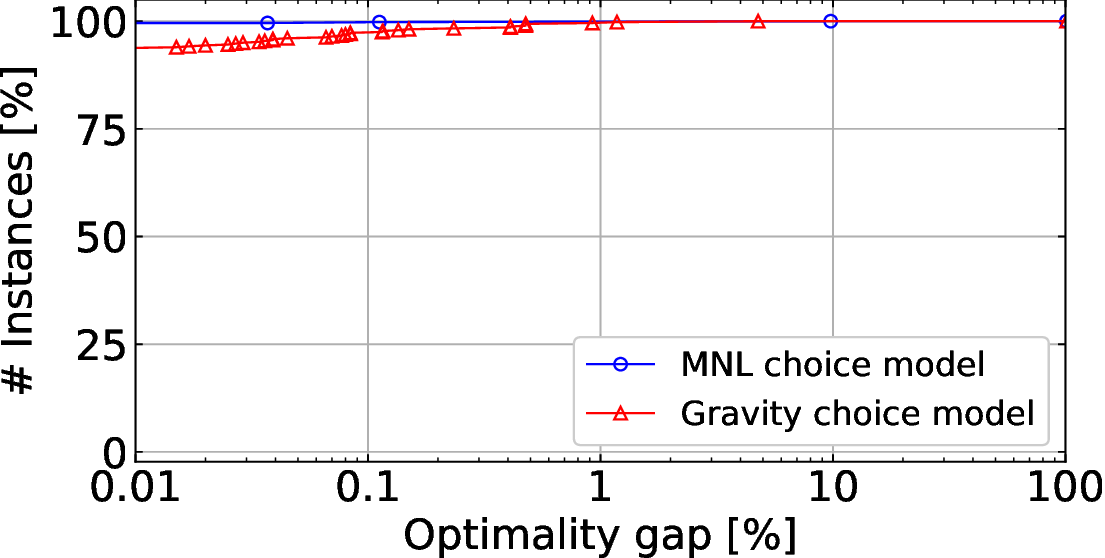}}
    \caption{Performance profiles of the CPU time and optimality gaps returned by \tbVCG: grouped by the MNL and gravity choice models.}
    \label{fig:choicerule}
\end{figure}

\begin{figure}[!h]
    \centering
    \resizebox{0.4\linewidth}{!}{
    \begin{tikzpicture}
        \begin{axis}[
            axis lines=middle,
            xlabel={$x$},
            ylabel={$y$},
            xmin=0, xmax=110,
            ymin=0, ymax=1.2,
            ytick={0,0.2,0.4,0.6,0.8,1},
            samples=200,
            domain=0:100,
            width=0.6\linewidth,
            height=0.42\linewidth,  
            legend style={at={(0.95,0.95)}, anchor=north east},
            tick label style={font=\Large}, 
            label style={font=\Large}, 
            legend style={font=\large}
            ]
            \addplot[blue, thick] {exp(-0.1*x)};
            \addlegendentry{$y = \exp(-0.1x)$}
            
            \addplot[red, thick, dashed] {1/(x+1)};
            \addlegendentry{$y = \frac{1}{x+1}$}
        \end{axis}
    \end{tikzpicture}}
    \caption{Attractiveness returned by the MNL choice model $\exp(-0.1x)$ and the gravity choice model $\frac{1}{x+1}$ with respect to the distance.}
    \label{funcvalue}
\end{figure}
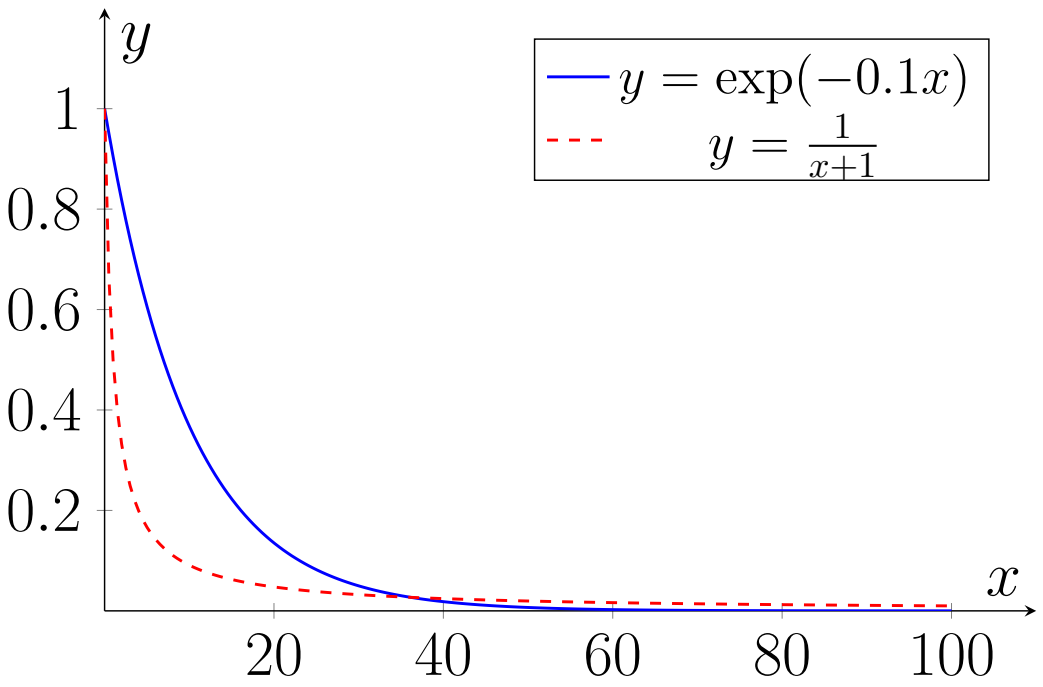

Next, we compare the performance of the proposed \VCG algorithm on \SCFLP instances under the MNL and gravity choice models.
\cref{fig:choicerule} plots the performance profiles of the CPU time and optimality gaps.
We observe that the blue-circle line corresponding to the MNL choice model is generally higher than the red-triangle line corresponding to the gravity choice model.
This indicates that \SCFLP instances under the MNL choice model are more computationally solvable by the proposed \VCG algorithm than those under the gravity choice model.
This may be explained by the difference in the attractiveness $\{w_{ij}\}/\{v_{ik}\}$ constructed by the MNL and gravity choice models.
To further verify this, we plot the attractiveness returned by the two choice models with respect to the distance in \cref{funcvalue}.
As observed in the figure, when the distance is small, the attractiveness returned by the gravity choice model changes more quickly than that returned by the MNL choice model.
As a result, in the gravity choice model, for any given customer, the very nearby facilities have high attractiveness while the remaining ones have low attractiveness.
These results show that the structure of the attractiveness of the facilities to the customers indeed has a relatively large impact on the performance of the proposed \VCG algorithm.

\subsubsection{Effect of heterogeneous $p$ and $q$}
\begin{figure}[!h]
    \centering
	\subfloat{\includegraphics[width=.47\textwidth]{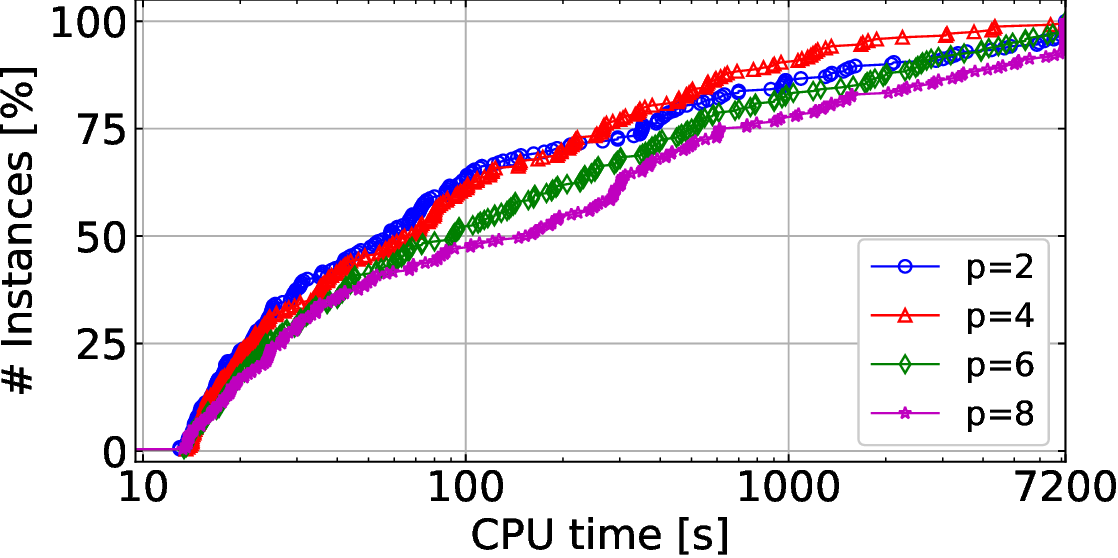}}
	\hfill
    \subfloat{\includegraphics[width=.47\textwidth]{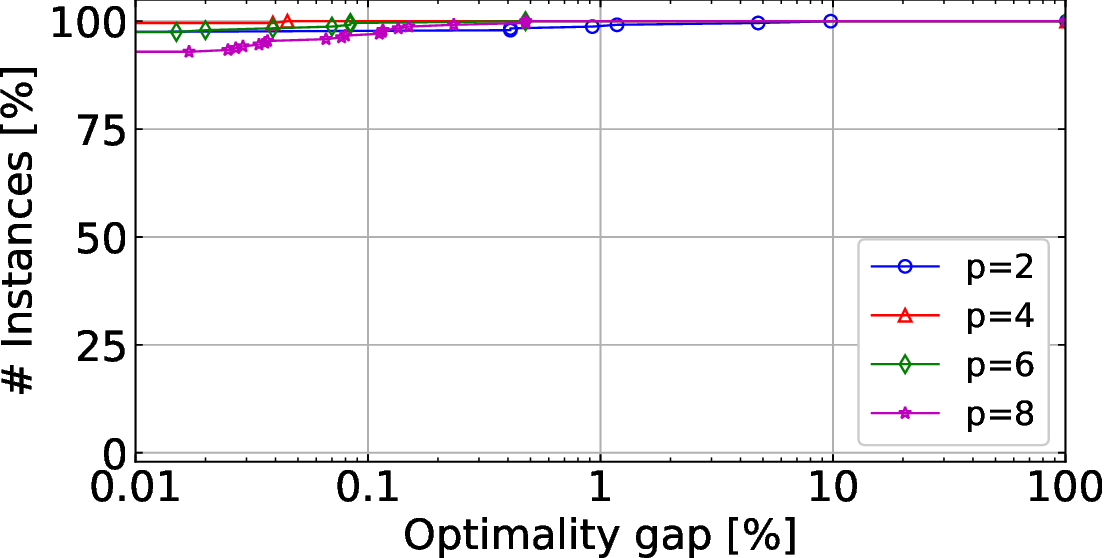}}
    \caption{Performance profiles of the CPU time and optimality gaps returned by \tbVCG: grouped by $p$.}
    \label{fig:p}
\end{figure}

\begin{figure}[!h]
    \centering
	\subfloat{\includegraphics[width=.47\textwidth]{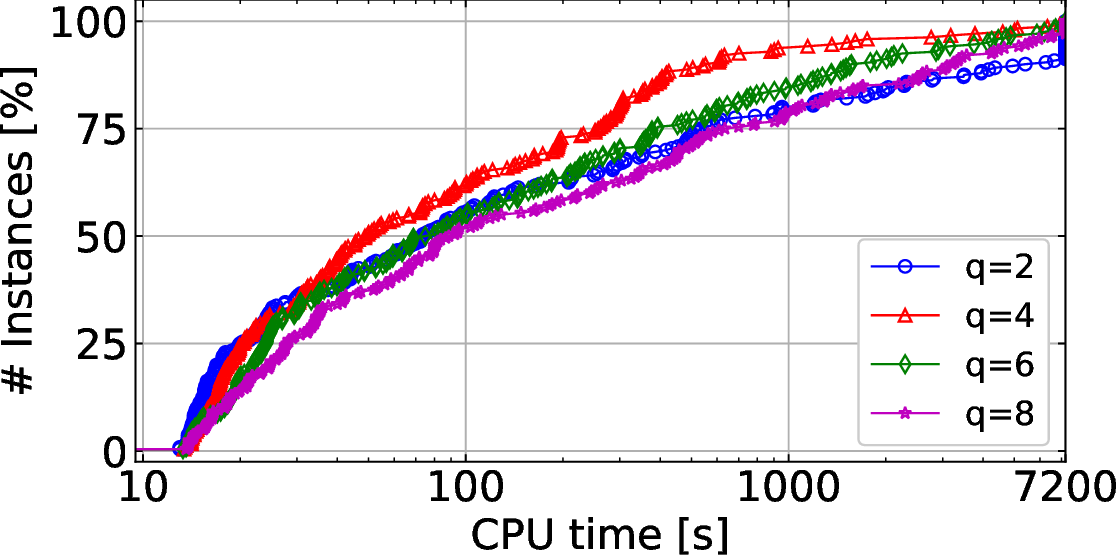}}
	\hfill
    \subfloat{\includegraphics[width=.47\textwidth]{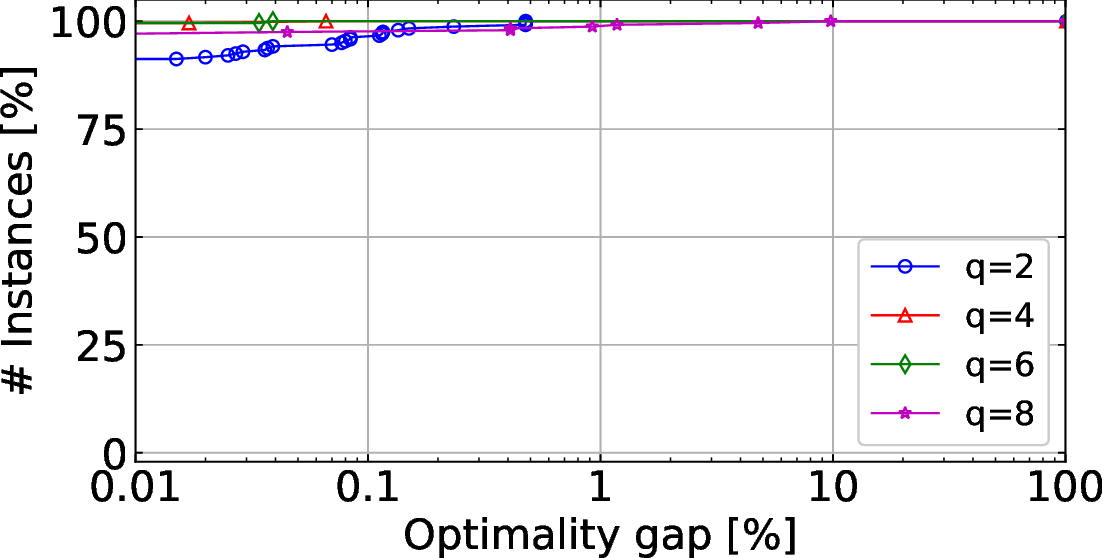}}
    \caption{Performance profiles of the CPU time and optimality gaps returned by \tbVCG: grouped by $q$.}
    \label{fig:q}
\end{figure}

\begin{figure}[!h]
    \centering
	\subfloat{\includegraphics[width=.47\textwidth]{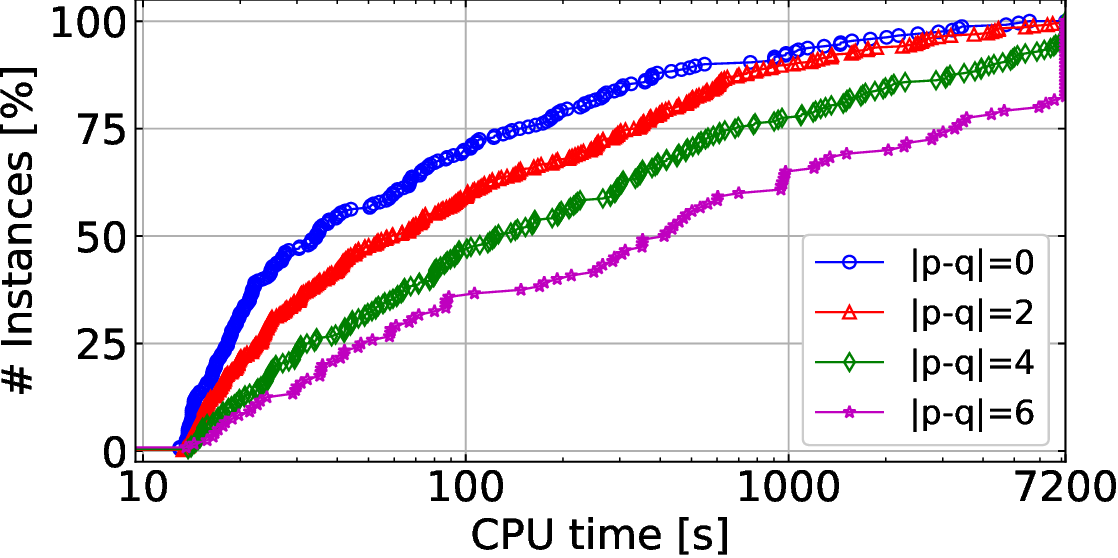}}
	\hfill
    \subfloat{\includegraphics[width=.47\textwidth]{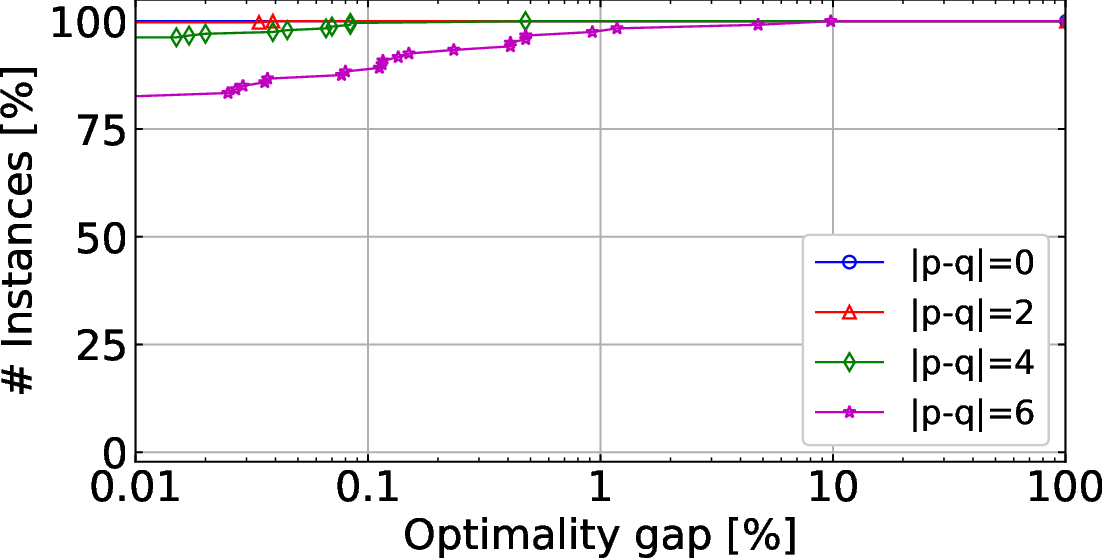}}
    \caption{Performance profiles of the CPU time and optimality gaps returned by \tbVCG: grouped by $|p-q|$.}
    \label{fig:p-q}
\end{figure}

\begin{figure}[!h]
    \centering
	\includegraphics[width=.47\textwidth]{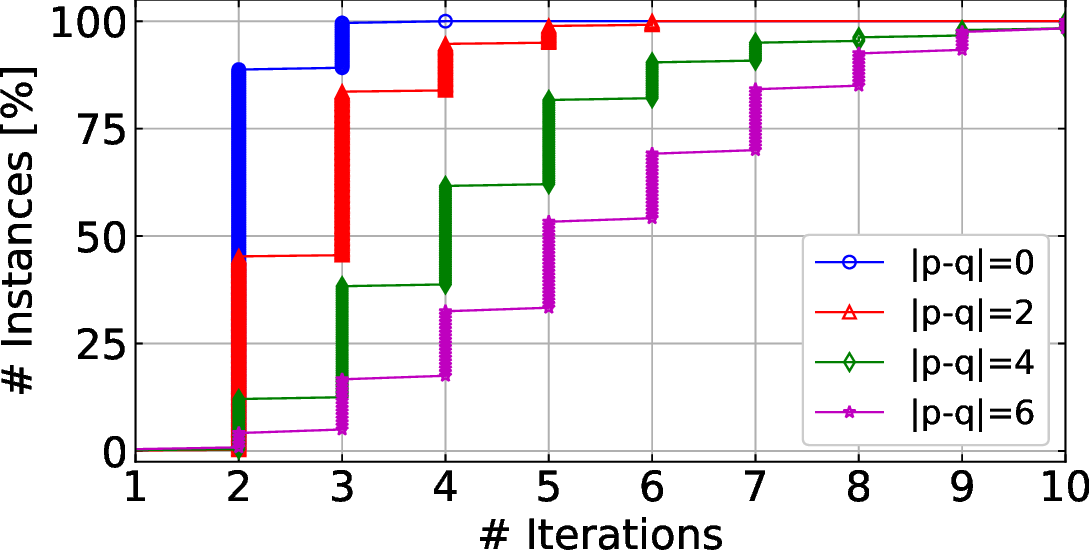}
    \caption{Performance profile of the number of iterations required by \tbVCG: grouped by $|p-q|$.}
    \label{fig:iter}
\end{figure}

Finally, we analyze the effect of varying $p$ and $q$ on the performance of setting \tbVCG in \cref{fig:p,fig:q,fig:p-q}.
Surprisingly, we observe from \cref{fig:p,fig:q} that there is no clear correlation between the computational difficulty of solving \SCFLP instances and changes in either $p$ or $q$.
However, as shown in \cref{fig:p-q}, when the absolute difference between $p$ and $q$ (i.e., $|p-q|$) increases, both the CPU time and optimality gaps increase.
This highlights a useful insight of the proposed \VCG algorithm in solving the \SCFLP with heterogeneous $p$ and $q$: the smaller the absolute difference $|p-q|$, the more efficient the proposed \VCG algorithm is.
To gain more insight, in \cref{fig:iter},
we plot the performance profile of the number of iterations required by the proposed \VCG algorithm under different $|p-q|$.
We observe that with the increasing $|p-q|$, \tbVCG requires more iterations for the algorithm to converge, thereby rendering it more difficult to find an optimal solution.

\section{Conclusions}\label{sect:conclusion}
In this paper, we have considered the \SCFLP under the proportional choice rule and developed an efficient \VCG algorithm based on a single-level \MINLP reformulation to find an optimal solution of the \SCFLP.
The proposed \VCG algorithm is achieved under a master-separation problem framework that iteratively solves the master and separation problems.
The master problem considers a subset of the follower's solutions, and solving it provides a valid upper bound for the \SCFLP and a leader's solution that defines the separation problem.
Given a solution of the master problem, the separation problem provides a valid lower bound for the \SCFLP and finds a new follower's solution, which enables us to add a new set of variables and constraints to the master problem to cut off the current infeasible solution.
The two \MINLP problems are solved via \LP-based \BnC algorithms in which the \OA cuts are used to approximate the nonlinear constraints and are separated on the fly.
One key advantage of the proposed \VCG algorithm is that the nonlinear constraints in the underlying formulation involve only a small number of ratio functions and are much simpler than those in the underlying formulation of the state-of-the-art \DCG algorithm of \citet{Qi2024}, which renders \roundone{the master problem more computational solvable} and achieve a better overall performance.
Extensive computational experiments on a testbed of benchmark instances demonstrated that the proposed \VCG algorithm significantly outperforms the state-of-the-art (exact) \DCG algorithm of \citet{Qi2024} by two orders of magnitude in terms of CPU time and is much more effective than the state-of-the-art (heuristic) evolutionary algorithm of \citet{Biesinger2016} in terms of solution quality.
In particular, using the proposed \VCG algorithm, we were able to prove optimality for many instances and find better feasible solutions than those in \citet{Biesinger2016}.

\vspace{0.7cm}
{\noindent\bf {Acknowledgments}}\\[4pt]
The authors would like to thank the editors and two anonymous reviewers for their insightful comments that significantly improved the quality of our work.

\appendix

\roundone{
\section{Proof of \cref{prop:example}}\label{sect:proof}
\begin{proof}
	We construct an example of the \SCFLP satisfying (i)--(ii) as follows. 
	For any positive integer $r$, let $\I=\J=\K=[2r]$, $p=q=r$,
	\begin{equation*}
		w_{ij}=
		\begin{cases}
			r+1, & \text{if}~ j=i; \\
			1,   & \text{if}~ j\neq i,
		\end{cases}
		~\forall~ i\in \I, ~j\in \J,
		\qquad
		v_{ik}=
		\begin{cases}
			10(r+1), & \text{if}~ k=i; \\
			10,      & \text{if}~ k\neq i,
		\end{cases}
		~\forall~ i\in \I, ~k\in \K,
	\end{equation*}
	and $d_i=1$ for all $i\in \I$.
	In this example, it follows that
	\begin{equation*}
		\X=\biggl\{x\in\{0,1\}^{2r}:\sum_{j\in \J} x_j=r\biggr\}
		~\text{and}~
		\Y=\biggl\{y\in\{0,1\}^{2r}:\sum_{k\in \K} y_k=r\biggr\}.
	\end{equation*}
	By construction,  $|\Y|=\binom{2r}{r}$ grows exponentially with the number of the follower's potential locations $|\K|$, which shows statement (i).
	We shall 
	prove statement (ii) by showing that there exists $x^0\in \X$ such that $\min_{y\in \Y'} L(x^0,y) > z$, where $z$ is the optimal value of problem \eqref{maxmin}.
	For any $x\in \X$ and $y\in \Y$, we let $\CS^x = \{j \in [2r] \,:\, x_j = 1\}$ and $\CS^y = \{k \in [2r] \,:\, y_k = 1\}$. 
	Then, $|\CS^x|= \sum_{j \in \J} x_j =r$, $|\CS^y| = \sum_{k \in \K} y_k = r$, 
	$|\CS^x \cap \CS^y| = \sum_{i\in[2r]}x_i y_i$, 
	$|\CS^x \backslash \CS^y| = |\CS^y \backslash \CS^x| = r-\sum_{i\in[2r]}x_i y_i$, and
	$|[2r]\backslash (\CS^x \cup \CS^y)| =  2r-\sum_{i\in[2r]}x_i y_i -2\left(r-\sum_{i\in[2r]}x_i y_i\right) =\sum_{i\in[2r]}x_i y_i$.
	For each customer $i\in \I$, the total attractiveness of the leader and the follower are
	$
		\sum_{j\in\J}w_{ij}x_j
		=(r+1)x_i+\sum_{j\in\J\backslash\{i\}}x_j
		=(r+1)x_i+(r-x_i)
		=r(1+x_i)
	$
	and
	$
        \sum_{k\in\K}v_{ik}y_k
        =10(r+1)y_i+10\sum_{k\in\K\backslash\{i\}}y_k
        =10(r+1)y_i+10(r-y_i)
        =10r(1+y_i)
	$,
	respectively.
	Thus, $L_i(x,y)$ can be computed as
	\begin{equation*}
		\begin{aligned}
			L_i(x,y)  & 
			= \frac{\sum_{j\in\J}w_{ij}x_j}{\sum_{j\in\J}w_{ij}x_j+ \sum_{k\in\K}v_{ik}y_k}\\
			&
			= \frac{r(1+x_i)}{r(1+x_i)+10r(1+y_i)}
			= \frac{(1+x_i)}{(1+x_i)+10(1+y_i)}
			=
			\begin{cases}
				\frac{1}{11}, & \text{if}~ i\in \CS^x \cap \CS^y; \\
				\frac{1}{6}, & \text{if}~ i\in \CS^x \backslash \CS^y; \\
				\frac{1}{21}, & \text{if}~ i\in \CS^y \backslash \CS^x; \\
				\frac{1}{11}, & \text{if}~ i\in [2r]\backslash (\CS^x \cup \CS^y),
			\end{cases}
		\end{aligned}
	\end{equation*}
	and
	\begin{equation}\label{tmp}
		\begin{aligned}
			L(x,y) 
			& = \sum_{i\in \I} d_i L_i(x,y) \\
			&=\frac{1}{11}\sum_{i\in[2r]}x_i y_i +\frac{1}{6}\left(r-\sum_{i\in[2r]}x_i y_i\right)
			+\frac{1}{21}\left(r-\sum_{i\in[2r]}x_i y_i\right) +\frac{1}{11}\sum_{i\in[2r]}x_i y_i\\
			&=\frac{2r}{11}+\frac{5}{154}\left(r-\sum_{i\in[2r]}x_i y_i\right).
		\end{aligned}
	\end{equation}
	Note that, for any $\hat{x} \in \X$, the unique optimal solution of problem $\min_{y\in\Y} L(\hat{x},y)$ is $\hat{y} = \hat{x}$ (so that $r- \sum_{i \in [2r]}\hat{x}_i \hat{y}_i = 0$).
	Thus, the optimal value of problem \eqref{maxmin} is
	\begin{equation*}
		z=\max_{x\in\X}\min_{y\in\Y}L(x,y) 
		= \max_{x\in\X} L(x,x)
		\overset{(a)}{=} \frac{2r}{11},
	\end{equation*}
	where (a) follows from \eqref{tmp} and $\sum_{i\in [2r]} x_i^2 = \sum_{i\in [2r]} x_i = r$ for  $x\in \X$.
	Letting $y^0\in\Y\backslash\Y'$ and $x^0=y^0$, then $x^0\in \X$.
	For any $y\in\Y'$, by $x^0 \in \Y\backslash \Y'$, $\sum_{i\in\I}x_i^0=r$, and $\sum_{i\in\I}y_i = r$, it must follow $\sum_{i\in\I}x_i^0y_i\leq r-1$.
	Therefore, it follows from \eqref{tmp} that
	\begin{equation*}
		\min_{y\in\Y'}L(x^0,y)
		\geq \frac{2r}{11}+\frac{5}{154}
		> \frac{2r}{11}
		= z. \qedhere
	\end{equation*}
\end{proof}
}

\roundone{
\section{Computational results on using the greedy approach to solve the separation problem \eqref{sp} in the proposed \VCG algorithm}\label{sect:inexact}

As discussed in the last paragraph of \cref{sect:sepa}, in addition to the exact approach to solve the separation problem \eqref{sp} in step 5 of \cref{algo:CRG}, 
we can also use an inexact approach, where problem \eqref{sp} is first solved approximately to find a solution $\bar{y} \in \Y$ satisfying
$ \hat{\theta} > \sum_{\ell\in [m]} \sum_{i\in \I_\ell} d_i L_i(\hat{x},\bar{y})$;
if such a solution cannot be found, problem \eqref{sp} is then solved exactly.
Here, we use the greedy algorithm of \citet{Benati2002} to approximately solve problem \eqref{sp}, or equivalently, problem \eqref{model:static}. 
In particular, the greedy algorithm starts with the solution $y := \boldsymbol{0}$, and then sequentially sets one entry of $y$ to one if it increases the most the objective function
value of problem \eqref{model:static}.
The procedure is repeated until  $\sum_{k\in\K} y_k = q$.
The greedy algorithm runs efficiently (with time complexity $\mathcal{O}(q|\K||\I|)$) and can usually identify a high-quality solution for problem \eqref{model:static} \citep{Benati2002}.}

\begin{table}[h]
	\centering
	\captionsetup{
		labelfont={color=roundonecolor},
		textfont={color=roundonecolor}
	}
	\caption{Performance comparison of the settings \tbVCG and \tbGreedy.}
	\label{tab:greedy-comparison}
    \roundone{
	\begin{tabular}{ccrrrrrrrrrr}
		\toprule
		$|\mathcal{I}|$ & \texttt{All} & \multicolumn{5}{c}{\tbVCG} & \multicolumn{5}{c}{\tbGreedy} \\
		\cmidrule(lr){3-7}\cmidrule(lr){8-12}
		&  & \tbS & \tbT & \tbMT & \tbST & \tbIT & \tbS & \tbT & \tbMT & \tbST & \tbIT \\
		\midrule
		50 & 36 & 36 & \textbf{30.8} & \textbf{23.7} & 5.5 & \textbf{2.6} & 36 & 33.8 & 27.0 & \textbf{5.2} & 3.0   \\
		100 & 36 & 23 & \textbf{3031.7} & \textbf{2955.7} & 84.2 & \textbf{4.0} & 21 & 3386.8 & 3368.6 & \textbf{17.4} & 4.9 \\
		\bottomrule
	\end{tabular}}\end{table}

\begin{table}[!htbp]
    \centering
    \captionsetup{
		labelfont={color=roundtwocolor},
		textfont={color=roundtwocolor}
	}
    \caption{Performance comparison of different partitions of $\I$ on instances with $|\I|=50$.}
    \label{tab:partition}
    \setlength{\tabcolsep}{2pt}
    \renewcommand{\arraystretch}{1.1}
    \small
    \roundtwo{
    \begin{tabular}{l@{\hspace{-5pt}}l@{\hspace{8pt}}*{18}{l}}
    \toprule
    \multirow{2}{*}{$p$} & \multirow{2}{*}{$q$}
        & \multicolumn{6}{c}{\tbVCGC}
        & \multicolumn{6}{c}{\tbVCGB}
        & \multicolumn{6}{c}{\tbVCGA} \\
    \cmidrule(r){3-8} \cmidrule(r){9-14} \cmidrule(r){15-20}
    & & \tbT & \tbIT & \tbMT & \tbST & \LPG & \tbSR
      & \tbT & \tbIT & \tbMT & \tbST & \LPG & \tbSR
      & \tbT & \tbIT & \tbMT & \tbST & \LPG & \tbSR \\
    \midrule
    2 & 2 & 14.0 & 2 & 8.8 & 3.7 & 27.7 & 5 & 14.4 & 2 & 8.7 & 4.0 & 30.8 & 9 & 14.3 & 2 & 8.7 & 4.0 & 34.9 & 9 \\
    2 & 3 & 14.9 & 2 & 9.1 & 4.3 & 34.3 & 5 & 16.6 & 2 & 10.1 & 4.8 & 39.6 & 9 & 15.8 & 2 & 9.6 & 4.6 & 39.5 & 14 \\
    2 & 4 & 16.0 & 2 & 8.8 & 5.7 & 41.4 & 8 & 25.8 & 2 & 18.3 & 5.8 & 41.2 & 10 & 28.4 & 2 & 9.3 & 17.5 & 44.9 & 13 \\
    2 & 5 & 19.1 & 2 & 9.4 & 8.1 & 42.6 & 9 & 19.1 & 2 & 10.1 & 7.4 & 41.4 & 10 & 18.9 & 2 & 9.7 & 7.5 & 46.0 & 9 \\
    3 & 2 & 13.7 & 2 & 8.6 & 3.6 & 19.7 & 8 & 14.5 & 2 & 8.8 & 4.0 & 17.9 & 9 & 23.1 & 2 & 17.4 & 4.0 & 23.6 & 10 \\
    3 & 3 & 13.8 & 2 & 8.5 & 3.7 & 26.6 & 5 & 14.5 & 2 & 8.8 & 4.0 & 26.3 & 6 & 25.2 & 2 & 19.3 & 4.2 & 27.3 & 12 \\
    3 & 4 & 16.5 & 2 & 10.0 & 4.9 & 27.8 & 8 & 17.9 & 2 & 11.1 & 5.0 & 30.4 & 11 & 21.3 & 2 & 12.4 & 7.2 & 32.3 & 18 \\
    3 & 5 & 17.4 & 2 & 10.2 & 5.5 & 30.4 & 9 & 20.1 & 2 & 11.1 & 7.3 & 30.8 & 8 & 29.1 & 2 & 20.7 & 6.7 & 34.6 & 11 \\
    4 & 2 & 13.7 & 2 & 8.7 & 3.5 & 15.7 & 6 & 25.9 & 2 & 19.7 & 4.4 & 12.9 & 8 & 24.7 & 2 & 18.2 & 4.8 & 15.9 & 12 \\
    4 & 3 & 14.0 & 2 & 8.7 & 3.8 & 17.3 & 6 & 22.7 & 2 & 17.0 & 4.0 & 18.8 & 10 & 16.8 & 2 & 11.1 & 4.0 & 18.6 & 20 \\
    4 & 4 & 17.3 & 2 & 10.7 & 5.0 & 22.6 & 6 & 19.4 & 2 & 13.0 & 4.7 & 22.9 & 7 & 27.4 & 2 & 21.1 & 4.6 & 22.8 & 22 \\
    4 & 5 & 18.8 & 2 & 10.3 & 6.9 & 23.9 & 8 & 22.9 & 2 & 13.8 & 7.4 & 24.9 & 11 & 34.7 & 2 & 25.4 & 7.5 & 24.9 & 18 \\
    5 & 2 & 18.9 & 2 & 13.6 & 3.8 & 11.5 & 6 & 19.9 & 2 & 14.0 & 4.2 & 11.3 & 8 & 32.6 & 2 & 26.8 & 4.1 & 12.5 & 13 \\
    5 & 3 & 14.5 & 2 & 9.1 & 3.9 & 16.0 & 7 & 16.9 & 2 & 10.8 & 4.4 & 15.5 & 9 & 19.6 & 2 & 13.6 & 4.4 & 17.4 & 10 \\
    5 & 4 & 16.4 & 2 & 10.2 & 4.6 & 20.1 & 9 & 17.5 & 2 & 10.9 & 4.9 & 18.9 & 10 & 25.7 & 2 & 19.2 & 4.9 & 20.3 & 12 \\
    5 & 5 & 22.2 & 2 & 13.3 & 7.4 & 19.1 & 8 & 26.4 & 2 & 18.3 & 6.4 & 21.2 & 12 & 52.9 & 2 & 43.0 & 8.2 & 20.7 & 23 \\
    6 & 2 & 22.5 & 2 & 17.2 & 3.6 & 9.3 & 7 & 22.4 & 2 & 16.6 & 4.2 & 8.4 & 9 & 43.3 & 2 & 37.4 & 4.2 & 10.2 & 10 \\
    6 & 3 & 24.0 & 3 & 17.8 & 4.7 & 13.4 & 9 & 36.5 & 3 & 21.6 & 13.2 & 12.2 & 11 & 61.0 & 3 & 54.0 & 5.3 & 12.7 & 17 \\
    6 & 4 & 17.3 & 2 & 10.6 & 5.1 & 14.6 & 5 & 18.5 & 2 & 11.4 & 5.5 & 16.3 & 8 & 38.0 & 2 & 30.9 & 5.5 & 16.0 & 11 \\
    6 & 5 & 23.8 & 2 & 15.6 & 6.7 & 16.1 & 5 & 29.4 & 2 & 20.9 & 6.9 & 18.4 & 10 & 69.5 & 2 & 60.9 & 7.0 & 17.6 & 14 \\
    7 & 2 & 23.5 & 3 & 18.1 & 3.8 & 7.5 & 7 & 45.0 & 3 & 38.9 & 4.3 & 7.2 & 11 & 75.0 & 3 & 69.0 & 4.4 & 8.1 & 12 \\
    7 & 3 & 21.9 & 2 & 16.2 & 4.1 & 9.6 & 8 & 41.8 & 2 & 34.3 & 5.8 & 10.2 & 10 & 54.7 & 2 & 48.7 & 4.3 & 9.8 & 17 \\
    7 & 4 & 17.4 & 2 & 10.4 & 5.5 & 11.7 & 7 & 20.9 & 2 & 13.0 & 6.2 & 13.2 & 12 & 36.0 & 2 & 27.9 & 6.4 & 12.8 & 15 \\
    7 & 5 & 26.7 & 3 & 16.6 & 8.5 & 13.7 & 6 & 37.0 & 3 & 26.1 & 9.2 & 15.0 & 10 & 79.4 & 3 & 68.3 & 9.4 & 13.9 & 17 \\
    8 & 2 & 32.0 & 3 & 26.1 & 4.3 & 5.9 & 8 & 61.1 & 3 & 54.5 & 4.8 & 5.7 & 12 & 133.7 & 3 & 127.0 & 4.8 & 6.8 & 17 \\
    8 & 3 & 25.3 & 3 & 19.1 & 4.6 & 8.3 & 8 & 47.8 & 3 & 38.0 & 8.2 & 8.5 & 11 & 114.6 & 3 & 107.9 & 5.0 & 9.0 & 19 \\
    8 & 4 & 27.2 & 3 & 19.7 & 6.0 & 10.4 & 7 & 43.9 & 3 & 35.7 & 6.5 & 11.0 & 11 & 93.2 & 3 & 85.1 & 6.5 & 10.9 & 16 \\
    8 & 5 & 39.8 & 3 & 28.0 & 10.3 & 11.5 & 6 & 69.9 & 3 & 59.2 & 9.1 & 12.2 & 10 & 193.2 & 3 & 183.7 & 7.8 & 11.5 & 21 \\
    9 & 2 & 28.6 & 3 & 23.2 & 3.9 & 5.0 & 7 & 90.1 & 3 & 84.1 & 4.4 & 5.5 & 9 & 235.0 & 3 & 228.9 & 4.4 & 5.3 & 18 \\
    9 & 3 & 27.7 & 3 & 21.7 & 4.4 & 8.0 & 7 & 60.0 & 3 & 53.7 & 4.7 & 7.7 & 9 & 172.2 & 3 & 165.6 & 4.9 & 7.4 & 16 \\
    9 & 4 & 29.8 & 3 & 22.4 & 5.9 & 10.6 & 8 & 60.7 & 3 & 52.2 & 6.8 & 9.3 & 9 & 142.8 & 3 & 134.4 & 6.7 & 9.1 & 17 \\
    9 & 5 & 66.2 & 4 & 53.4 & 11.3 & 9.7 & 7 & 194.9 & 4 & 183.4 & 9.8 & 10.1 & 8 & 471.3 & 4 & 460.0 & 9.6 & 10.2 & 18 \\
    10 & 2 & 155.6 & 6 & 149.4 & 4.7 & 4.3 & 7 & 721.5 & 6 & 714.1 & 5.5 & 4.5 & 13 & 1450.3 & 6 & 1442.9 & 5.5 & 4.7 & 19 \\
    10 & 3 & 18.6 & 2 & 13.4 & 3.6 & 5.7 & 6 & 29.6 & 2 & 23.9 & 4.0 & 6.0 & 9 & 67.8 & 2 & 62.2 & 4.0 & 6.3 & 15 \\
    10 & 4 & 45.0 & 3 & 38.3 & 5.1 & 7.9 & 6 & 113.0 & 3 & 105.6 & 5.6 & 7.8 & 10 & 397.8 & 3 & 390.4 & 5.7 & 7.6 & 16 \\
    10 & 5 & 172.9 & 6 & 157.6 & 13.7 & 8.0 & 7 & 339.5 & 5 & 325.9 & 11.9 & 8.7 & 10 & 947.5 & 6 & 931.8 & 14.0 & 8.6 & 19 \\
    \midrule
    \texttt{Sol.} & & 36/36 & & & & & & 36/36 & & & & & & 36/36 & & & & & \\
    \texttt{Ave.} & & 30.8 & & 23.7 & 5.5 & 16.3 & 7
        & 66.6 & & 58.8 & 6.1 & 16.7 & 10
        & 146.9 & & 139.0 & 6.2 & 17.6 & 15 \\
    \bottomrule
    \end{tabular}}
\end{table}

\roundone{
\cref{tab:greedy-comparison} summarizes the computational results returned by the proposed \VCG algorithm and by the variant where the above greedy approach is used to approximately solve problem \eqref{sp}, denoted as  \tbGreedy.
For each setting, we report the number of instances solved to optimality (\tbS), 
average CPU time in seconds (\tbT), 
average CPU time spent in solving the master problems (\tbMT), 
average CPU time spent in solving the separation problems (\tbST), and 
average number of iterations (\tbIT).
We observe that \tbGreedy spends less computational effort than \tbVCG in solving the separation problems.
However, \tbGreedy requires more iterations to converge, thereby spending much more computational effort in solving the master problems. 
Overall, \tbVCG outperforms \tbGreedy, confirming the advantage of solving  the separation problems exactly in the proposed \VCG algorithm.
}

\roundtwo{\section{Computational results of the proposed \VCG algorithm with different partitions}\label{appendix:C}}

\roundtwo{In this section, we conduct experiments to compare the performance of the proposed \VCG algorithm with different partition sizes, where $|\I_\ell|=1,2,5$ for $\ell \in [m]$, denoted as \tbVCGC, \tbVCGB, and \tbVCGA, respectively. 
Computational results on benchmark instances of \citet{Biesinger2016} with $|\I|=50$ are summarized in \cref{tab:partition}.
We report the results using the same performance measures and notations as in \cref{sect:compare_VCG_DCG}.}
\roundtwo{We can observe from \cref{tab:partition} that compared with \tbVCGB and \tbVCGA, \tbVCGC generally yields a tighter \LP relaxation bound and fewer separation rounds, and consequently, the computational efforts spent in solving the master problems are much smaller. 
This result confirms the advantage of setting the partition as $\{\{\ell\}\}_{\ell\in \I}$ in the proposed \VCG algorithm, which is consistent with the theoretical analysis in \cref{sect:master},
where we establish that the stronger \LP relaxation bound and the manner of approximating the nonlinear function $L(x,y)$ more quickly  enable the \BnC algorithm based on problem \eqref{MP_MILP} to perform better than that based on problem \eqref{MP2}.
Due to the two advantages, \tbVCGC achieves the best performance among the three settings.
Indeed, the average total CPU times returned by \tbVCGB and \tbVCGA are {$66.6$} and {$146.9$} seconds, while that returned by \tbVCGC is {$30.8$} seconds.
}

\bibliography{shorttitles.bib,SCFLP.bib}
\bibliographystyle{apalike}

\end{document}